\documentclass{amsart}
\usepackage[utf8]{inputenc}
\usepackage{amsmath, amssymb, amsthm, esint, hyperref}
\usepackage{graphicx}

\usepackage{enumerate}

\usepackage{wrapfig}
\usepackage{tikz}
\usetikzlibrary{decorations.fractals}
\newtheorem{theorem}{Theorem}[section]
\newtheorem{lemma}[theorem]{Lemma}

\theoremstyle{definition}
\newtheorem{definition}[theorem]{Definition}
\newtheorem{example}[theorem]{Example}
\newtheorem{xca}[theorem]{Exercise}

\theoremstyle{remark}
\newtheorem{remark}[theorem]{Remark}

\numberwithin{equation}{section}

\hypersetup{
  pdftitle={Lecture notes on Reifenberg theorem: generalizations and applications},
  pdfauthor={Paolo de Donato, Daniele Valtorta},
  pdfsubject={},
  pdfkeywords={},
}
\title{Reifenberg theorem: generalizations and applications}
\author{Paolo De Donato}
\address{Institute for Theoretical Sciences, Westlake University, No. 600, Dunyu Road, Xihu District, Hangzhou, Zhejiang, 310030, China}
\email{paolo@westlake.edu.cn}

\author{Daniele Valtorta}
\address{Department of Mathematics and Applications, University of Milan-Bicocca, Piazza dell'Ateneo Nuovo, 1 - 20126, Milan - Italy - EU}
\curraddr{}
\email{daniele.valtorta@unimib.it}
\thanks{}


\date{}

\newcommand{\symbb}[1]{\mathbb{#1}}
\newcommand{\symcal}[1]{\mathcal{#1}}
\newcommand{\dist}{\mathrm{dist}}

\newcommand{\cH}{\mathcal{H}}

\newcommand{\vecspan}{\mathrm{span}}

\newcommand{\N}{\symbb{N}}

\newcommand{\R}{\symbb{R}}
\newcommand{\C}{\symbb{C}}

\newcommand{\norm}[1]{\left\|#1\right\|}
\newcommand{\ps}[2]{\left\langle#1,#2\right\rangle}
\newcommand{\ton}[1]{\left(#1\right)}
\newcommand{\qua}[1]{\left[#1\right]}
\newcommand{\cur}[1]{\left\{#1\right\}}
\newcommand{\abs}[1]{\left|#1\right|}

\newcommand{\B}[2]{B_{#1}\ton{#2}}
\newcommand{\Bk}[3]{B^{#1}_{#2}\ton{#3}}

\newcommand{\hdist}[2]{d_{\cH}\ton{#1, #2}}
\newcommand{\fun}[3]{#1 : #2 \rightarrow #3}
\newcommand{\iset}[2]{\left\{#1 \textrm{ s.t. } #2\right\}}
\newcommand{\Hms}[1]{\symcal{H}^{#1}}
\newcommand{\tspace}[2]{T_{#2}#1}

\newcommand{\hol}{H\"older }

\newcommand{\grass}[2]{G\ton{#2, #1}}
\newcommand{\agrass}[2]{AG\ton{#2, #1}}
\newcommand{\grassr}[3]{G\ton{#3, #2; #1}}
\newcommand{\rhdist}[4]{d_{\cH| \B{#3}{#4}}\ton{#1, #2}}
\DeclareMathOperator{\im}{im}
\DeclareMathOperator{\supp}{supp}

\newcommand{\eqdef}{=}

\begin{document}
\begin{abstract}
In these lecture notes we will cover some aspects of the classical Reifenberg theorem and some of its generalizations, in particular related to Jones' $\beta$ number estimates. We start with some preliminaries, the classical Reifenberg theorem with a sketch of its proof, and then move on to discuss generalized versions of Reifenberg theorem.

After this, we present some applications to the analysis of singularities in GMT, focussing in particular on harmonic maps, and giving references for some other applications.

The aim of the lectures given at Westlake Winter School was to give an overview and a general idea of the main techniques involved in the proof, and this aim is reflected in these lecture notes. Precise references are given in the text for the missing details.
\end{abstract}

\maketitle

% Table of contents cause errors and it is not present in the template
% so I think it should be removed
%\tableofcontents

%\section*{Acknowledgements}
%These lecture notes have been written during the Westlake Winter School 2026, organized by prof. Thierry de Pauw, whom we thank for the wonderful organization.

\section{Preliminaries}
% !TeX root = Westlake_lecture_notes.tex
For any metric space $\ton{M, d}$ we can define the \emph{Hausdorff distance} between two nonempty bounded subsets $A$ and $B$ as follows:
\begin{gather*}
\hdist{A}{B}\eqdef\inf\iset{r>0}{A\subseteq\B{r}{B}, B\subseteq\B{r}{A}}
\end{gather*}
where $\B{r}{A}\eqdef\iset{x\in M}{\dist\ton{x, A}<r}$.

The Hausdorff distance in some sense measures how much the shapes of two sets differ, a smaller Hausdorff distance usually means the two subsets are more similiar. Despite the name, the Hausdorff distance may be zero even for two nonequal subsets, consider for example $M=\R$, $A=(0, 1)$ and $B=[0, 1]$.

\begin{xca}
If we denote by the symbol $\symcal{K}(M)$ the set of all compact subsets of $M$, prove that $\ton{\symcal{K}(M), d_{\symcal{H}}}$ is a metric space and:
\begin{itemize}
\item if $(M, d)$ is complete then $\ton{\symcal{K}(M), d_{\symcal{H}}}$ is complete too;
\item if $(M, d)$ is totally bounded then $\ton{\symcal{K}(M), d_{\symcal{H}}}$ is totally bounded too.
\end{itemize}
\end{xca}

When $M$ is also a vector space and its distance $d$ is induced by a norm then the Hausdorff distance gains additional properties, for example for every $A, B\subseteq M$:
\begin{align*}
\hdist{A}{B}=\hdist{x+A}{x+B}\quad &\forall x\in M\\
\hdist{\alpha A}{\alpha B}=\alpha\hdist{A}{B}\quad &\forall\alpha>0\,.
\end{align*}
For future convenience, we also introduce a ``local rescaled'' version of the Hausdorff distance on Banach spaces:
\begin{gather*}
\rhdist{A}{B}{r}{x}\eqdef\frac{\hdist{A\cap\B{r}{x}}{B\cap\B{r}{x}}}{r}
\end{gather*}
so that the previous properties become:
\begin{align*}
\rhdist{v+A}{v+B}{r}{v+x}=\rhdist{A}{B}{r}{x}\quad &\forall v\in M\\
\rhdist{\alpha A}{\alpha B}{\alpha r}{\alpha x}=\rhdist{A}{B}{r}{x}\quad &\forall\alpha>0
\end{align*}
thus
\begin{gather*}
\rhdist{A}{B}{r}{x}=\rhdist{\frac{A-x}{r}}{\frac{B-x}{r}}{1}{0}\,.
\end{gather*}

For any vector space $V$ we denote with $\grass{V}{k}$, $\agrass{V}{k}$ respectively the sets of $k$-dimensional linear and $k$-dimensional affine subspaces of $V$.
An interesting observation is that for general sets, $A\subseteq \B r B$ definitely does not imply $B\subseteq \B r A$, or even $B\subseteq \B {Cr} A$. However a version of this is true if we are dealing with linear or affine spaces \textit{of the same dimension}.
In particular, we have the following:

\begin{lemma}
Let $A, B\in\agrass{V}{k}$ with $V$ Banach space, if
\begin{gather}
A\cap\overline{\B{\frac{1}{2}}{0}}\neq\emptyset\label{scale lemma 1}\\
A\cap\B{1}{0}\subseteq\B{r}{B}\label{scale lemma 2}
\end{gather}
for some $r>0$ then $\rhdist{A}{B}{1}{0}\leq c_kr$ for some constant $c_k$ depending only on $k$.
\end{lemma}
\begin{proof}
See for example \cite[Lemma 3.17]{ENV_HB}. The idea is to exploit the existence of affine basis for $A$ and $B$ with the same cardinality.
\end{proof}

\subsection{Exercises}
Solve the following exercises:

\begin{xca}
Prove that
\begin{gather*}
\hdist{A}{B}=\max\cur{\sup_{x\in A}\dist\ton{x, B}, \sup_{y\in B}\dist\ton{y, A}}
\end{gather*}
for every couple of nonempty bounded subsets $A, B\subseteq M$.
\end{xca}

In the following exercises we will assume $V$ is a finite dimensional vector space.
\begin{xca}
Prove that if $0<s<r$, $A$ is a subset of $V$ with $A\cap\B{s}{0}\neq\emptyset$ and $W$ is a vector subspace of $V$, then $\rhdist{A}{W}{s}{0}\leq\frac{2r}{s}\rhdist{A}{W}{r}{0}$. Why we cannot remove the factor $2$ in the previous inequality? What happens if $W$ is just a convex subset containing the origin?
\end{xca}

\begin{xca}
Let $\ton{V, \norm{\cdot}}$ be a Banach space, for every $k\in\N$, $r>0$ set
\begin{gather*}
\grassr{r}{V}{k}\eqdef\iset{W\cap\overline{\B{r}{0}}}{W\in\grass{V}{k}}\,.
\end{gather*}
Prove that $\grassr{1}{V}{k}$ is closed in $\ton{\symcal{K}(V), d_{\symcal{H}}}$. In particular, the space $\ton{\grass{V}{k}, d_{\symcal{H}|\B{1}{0}}}$ is a complete metric space which is also compact when $V$ is finite-dimensional.

\textit{Hints:} First prove that every accumulation point is a cone. Then, prove that the vector subspace generated by that cone has dimension at most $k$. Finally, prove the statement.
\end{xca}

\begin{xca}
Let now $W, Z\in\agrass{V}{k}$ with $w\in W, z\in Z$. Prove that there exists a constant $C_k>0$ such that
\begin{gather*}
\rhdist{W-w}{Z-z}{1}{0}\leq C_k\rhdist{W}{Z}{r}{x}
\end{gather*}
for any ball $\B{r}{x}$ such that $\B{r/2}{x}$ has nonempty intersection with both $W$ and $Z$.
\end{xca}

\section{Classical Reifenberg theorem}
% !TeX root = WestlakeLectureNotes.tex
A celebrated theorem by Reifenberg \cite{reif_orig} (see also \cite{simon_squash,Naber_Park}) states that if a subset $S\subset \R^n$ is sufficiently close to $k$-dimensional plane at all points and scales, then this set is $C^{0,\alpha}$-equivalent to a $k$-dimensional flat plane.

We express the property for a set $S\subseteq\R^n$ to be sufficiently close to a $k$-dimensional plane at every point and scale of $\B 20$ by saying that for every $x\in\B{2}{0}$ and every $0\leq r\leq 2$ there exists $L_{x, r}\in\agrass{\R^n}{k}$ such that
\begin{gather*}
 \inf_{L_{x,r}\in\agrass{\R^n}{k}}\rhdist{S}{L_{x,r}}{r}{x}\leq \delta
\end{gather*}
for a $\delta>0$ sufficiently small. Notice that the point $x$ does not necessarily lie on $S$, and in turn may happen that $x\notin L_{x, r}$ (see exercise \ref{pass center}). We call any set $S$ satisfying the previous assertion a $\delta$\textbf{-Reifenberg flat} set on the ball $\B 10$. Notice that our definition of Reifenberg flat on $\B 1 0$ requires something to be true on $\B 2 0$ in order to handle boundary behaviour around $\partial \B 1 0$. With standard arguments, this can be replaced by a ball of radius $1+\tau$ for some $\tau >0$.

Finally, it is useful to notice that, up to the original domain, the $\delta$-Reifenberg flatness is \textbf{translation} and \textbf{scale-invariant}. In other words, if $A$ is $\delta$-Reifenberg flat, then for all $x\in \B 2 0$ and $r\leq 2-\abs x$, the set $(S-x)/r$ is $\delta$-Reifenberg flat.

In particular, we have
\begin{theorem}[Reifenberg's topological disk theorem]\label{th_Reif_standard}
For all $\alpha\in [0,1)$, there exists $\delta=\delta(n,\alpha)$ such that the following holds. Let $S\subset \R^n$ be a closed set such that for all $x\in \B 2 0$ and $r\leq 2$:
\begin{gather*}
 \inf\iset{\rhdist{S}{L_{x,r}}{r}{x}}{L_{x,r} \in\agrass{\R^n}{k}}\leq \delta\, ,
\end{gather*}
then there exists a $C^{0,\alpha}$ map $\fun{\phi}{\R^k}{\R^n}$ satisfying
\begin{gather*}
 S\cap \B 1 0 \subset \phi\ton{\Bk k{1+C(n)\delta }{0}}\subset S\cap \B {1+2C(n)\delta} 0\, .
\end{gather*}
where $\Bk krx$ is a ball in $\R^k$. Moreover, $\phi$ is $C^{0,\alpha}$ bi-\hol onto its image, with $C^{0,\alpha}$ bi-\hol norm bounded by $1+C(n)\delta$.
\end{theorem}

Before moving to the proof of this classical result, we discuss some examples related to the Reifenberg-flat condition in order to illustrate it better.

\subsection{Examples}
\begin{figure}
\centering
\includegraphics[scale=1.0]{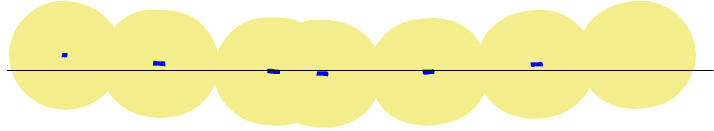}
%\beginpgfgraphicnamed{set_with_holes}
%\begin{tikzpicture}
%\pgfsetxvec{\pgfpoint{0.4pt}{0}}
%\pgfsetyvec{\pgfpoint{0}{0.4pt}}
%\input{set_with_holes.pgf}
%\end{tikzpicture}
%\endpgfgraphicnamed
\caption{A surface with several holes is not $\delta$-Reifenberg  flat.}\label{surf with holes}
\end{figure}

\begin{example}[$C^2$ embedded submanifolds are locally $\delta$-Reifenberg flat for any $\delta$.]\label{exp embedded}
Take any $C^2$-embedded $k$-submanifold $\symcal{S}$ in $\R^n$, then every point $x$ in $\symcal{S}$ has a neighborhood in which our submanifold can be represented as the graph of a $C^2$ function. Therefore, up to rescaling, we can assume without loss of generality that $\symcal{S}$ is entirely the graph of some $C^2$ function $\fun{F}{\Bk{k}{r_0}{0}}{\R^{n-k}}$ with $F(0)=0$, $\nabla F(0) = 0$, $\abs{\nabla^2 F}\leq K$ and $r_0$ sufficiently small, depending on $K$.

Using the differentiability property of $F$, it straightforward to prove that
\begin{gather*}
\sup_{y\in\symcal{S}\cap\B{r}{x}}\dist\ton{y, \ton{x+\tspace{\symcal{S}}{x}}\cap\B{r}{x}}\leq Kr_0 r\,.
\end{gather*}
However, a bit more care is needed when we try to get a similar estimate for the other quantity $\sup_{y\in\ton{x+\tspace{\symcal{S}}{x}}\cap\B{r}{x}}\dist\ton{y, \symcal{S}\cap\B{r}{x}}$ which cannot be satisfied when the projection of $\symcal{S}\cap\B{r}{x}$ on $(x+\tspace{\symcal{S}}{x})\cap\B{r}{x}$ is ``too small'' (look for example Figure \ref{surf with holes}).

Anyway, differentiability properties of $F$ imply that such projection still contains $\ton{x+\tspace{\symcal{S}}{x}}\cap\B{c r}{x}$ where $c>0$ is a constant only depending on $Kr_0$, which is sufficient to prove that
\begin{gather*}
\sup_{y\in\ton{x+\tspace{\symcal{S}}{x}}\cap\B{r}{x}}\dist\ton{y, \symcal{S}\cap\B{r}{x}}\leq CKr_0 r
\end{gather*}
thus setting $r_0<\delta/(CK)$ we immediately get that $\symcal{S}$ is $\delta$-Reifenberg.
\end{example}

\begin{example}
 The $C^2$ assumption in the previous example can obviously be relaxed. In particular, any $C^{1,\alpha}$ manifold would still be easily seen to be Reifenberg flat with an estimate of the form
 \begin{gather*}
  \sup_{y\in\ton{x+\tspace{\symcal{S}}{x}}\cap\B{r}{x}} \dist\ton{y, \symcal{S}\cap\B{r}{x}}\leq CK\ton{r_0 r}^\alpha\, .
 \end{gather*}
 This clarifies immediately that Lipschitz graphs are borderline, in the sense that $\tspace{S}{x}$ may not be defined in general, and scaling doesn't improve on the Reifenberg flatness at scales one. As a standard example to keep in mind, consider a cone in $\R^n$. As long as the aperture of the cone is small enough as a function of $\delta$, then this is $\delta$-Reifenberg flat, but rescaling doesn't improve on the $\delta$-Reifenberg flatness.
\end{example}

\subsection{Exercises}
An instructive exercise is to prove the following.
\begin{xca}\label{pass center}
In the definition of $\delta$-Reifenberg flat set, the affine space $L_{x, r}$ is not required to pass through $x$. Prove that, if $V_{x, r}\in\grass{\R^n}{k}$ is the vector subspace parallel to $L_{x, r}$, and $S$ is $\delta$-Reifenberg flat for sufficiently small $\delta$, then there exists a constant $C>0$ such that for every $x\in S\cap\B{2}{0}$, $0<r<2$ we have
\begin{gather*}
\rhdist{S}{x+V_{x, r}}{r}{x}\leq C\delta\, .
\end{gather*}
In other words, we can assume without loss of generality that $x\in L_{x, r}$ when $x\in S\cap\B{2}{0}$ and $\delta$ is small.
\end{xca}

\begin{xca}
 Let $S\subset \R^n$ be a $\delta$-Reifenberg flat set. If $\delta\leq \delta(n)$ is small enough, the approximating planes $L_{x,r}$ have the same dimension.
\end{xca}

In the spirit of the $C^2$ submanifold example, it is reasonably easy to see that
\begin{xca}
Let $\symcal{S}\subset \R^n$ be a compact embedded $C^1$ submanifold without boundary. Then there exists a radius $r_0$ such that for all $x\in \symcal S$, $\symcal{S}\cap \B{r_0}{x}$ is $\delta$-Reifenberg flat.
\end{xca}

\subsection{Proof of theorem \texorpdfstring{\ref{th_Reif_standard}}{}}
We will present here a proof of Reifenberg's classical theorem following closely the one given in \cite{simon_squash}, which relies on approximating $S'\eqdef S\cap\B{1}{0}$ with a sequence $M_i\subseteq\R^n$ of smooth submanifolds ``at scale $r_i=8^{-i}$'', in the sense that $S$ and $M_i$ will be built to be $C\delta r_i$ close to each other. This sequence $M_i$ will be defined inductively on $i$, starting with $M_0\in AG(k,\R^n)$, together with a smooth map $\fun{\sigma_i}{\R^n}{\R^n}$ such that $M_i=\sigma_i\ton{M_{i-1}}$ when $i\geq 1$, $\sigma_i(x)=x$ when $x\notin\B{2r_i}{E_i}$ and
\begin{gather*}
\abs{\sigma_i(x)-x}\leq Cr_i
\end{gather*}
where $r_i\eqdef 8^{-i}$. Via standard arguments it is then easy to prove that $M_i$ and the original affine $M_0$ are uniformly bi-\hol, property that can be transferred to the limit $S'=\lim_{i\to \infty}M_i$.

\vspace{5mm}
To be more precise, for each $i\in\N_0$ we define a finite set of points $E_i\eqdef\cur{p_{i1}, p_{i2}, \dotsc, p_{il_i}}\subseteq S'$ such that the family of balls $\cur{\B{r_i/2}{y_{ij}}}_j$ is a maximal family of pairwise disjoint balls with centers in $S'$. We immediately have $S'\subseteq\bigcup_{p\in E_i}\B{r_i}{p}$ and $\abs{p_{ia}-p_{ib}}\geq r_i$ if $a\neq b$.

Thanks to exercise \ref{pass center}, we can assume without loss of generality that $x\in L_{x, r}$ for each $x\in S'$, $0<r<2$. We first set $M_0\eqdef L_{0, 1}$, and thus $\rhdist{S}{M_0}{1}{0}<\delta$, $E_0\eqdef\cur{0}$ and $\sigma_0\eqdef \pi_{L_{0, 1}}$ where $\pi_{L_{0, 1}}$ is the orthogonal projection on the affine subspace $L_{0, 1}$.

Assume now we have already found $M_i, E_i$ and $\sigma_i$ for some $i\geq 0$. Let $E_{i+1}$ be any suitable finite set of points on $S'$, by the very definition of $\delta$-Reifenberg flat set we have
\begin{gather*}
\rhdist{S}{L_{p_{i+1, a}, 8r_{i+1}}}{8r_{i+1}}{p_{i+1, a}}<\delta.
\end{gather*}
The following lemma proves that our approximating planes do not change too much when their center points are sufficiently near:

\begin{lemma}\label{lemma_tilting_classical}
Let $S$ be $\delta$-Reifenberg flat, then for every $0<s/8<r<8s<1$ and every $x, y\in S$ with $\abs{x-y}<8s$ we have
\begin{gather*}
\rhdist{V_{x,r}}{V_{y,s}}{1}{0}+\frac{\dist\ton{y, L_{x,r}}}{s}\leq C\delta
\end{gather*}
for some constant $C>0$, where $V_{x, r}$ is the linear subspace parallel to $L_{x, r}$.
\end{lemma}
\begin{proof}
Exercise for the reader, follows from the triangular inequality of the Hausdorff distance.
\end{proof}

Therefore, we get the following continuity estimates:
\begin{align}
\rhdist{L_{p_{i+1, a}, 8r_{i+1}}}{L_{p_{i+1, b}, 8r_{i+1}}}{8r_{i+1}}{p_{i+1, a}}\leq & C\delta\label{plane continuity}\\
\rhdist{L_{p_{i+1, a}, 8r_{i+1}}}{L_{p_{i, b'}, 8r_{i}}}{8r_{i+1}}{p_{i+1, a}}\leq & C\delta\notag
\end{align}
provided $\abs{p_{i+1, a}-p_{i+1, b}}, \abs{p_{i+1, a}-p_{i, b'}}<6r_{i}$.

Next, remember that $\grass{\R^n}{k}$ is a compact smooth embedded submanifold in $\R^{n^2}$, identified as the space of linear endomorphisms of $\R^n$, with respect to the embedding $V\in\grass{\R^n}{k}\rightarrow \pi_V\in\R^{n^2}$ where $\pi_V$ is the orthogonal projection of $V$. Moreover, the Hilbert-Schmidt norm induces on $\grass{\R^n}{k}$ a distance that is bi-Lipschitz equivalent to the already defined Hausdorff distance between linear subspaces.

We can then define an application $\fun{P_{i+1}}{E_{i+1}}{\grass{\R^n}{k}}$ such that $P_{i+1}\ton{p_{i+1, a}}=V_{p_{i+1, a}, 8r_{i+1}}$. By \eqref{plane continuity} we get $\abs{P_{i+1}(p)-P_{i+1}(q)}<C\delta$ whenever $\abs{p-q}<6r_{i+1}$, therefore we can use the following extension lemma to extend $f$ on $\B{2r_{i+1}}{E_{i+1}}$.

\begin{lemma}
Fix $\epsilon, r>0$ and a finite set $P\eqdef\cur{p_1, p_2, \dotsc, p_l}\subseteq\R^n$ with $\abs{p_i-p_j}>r$ if $i\neq j$.

Let $\fun{f}{P}{\R^d}$ be so that
\begin{gather*}
\abs{p_i-p_j}\leq 6r\Rightarrow\abs{f\ton{p_i}-f\ton{p_j}}\leq \epsilon
\end{gather*}
then we can find a $C^\infty$ extension $\fun{\tilde{f}}{\B{2r}{E}}{\R^d}$ with
\begin{align*}
\abs{\nabla\tilde{f}}\leq & \frac{C_n\epsilon}{r}\\
\abs{\tilde{f}(x)-f(p_i)}\leq & C_n\epsilon\quad\text{if }x\in\B{2r}{p_i}
\end{align*}
for a constant $C_n$ that only depends on $n$.

Additionally, if there exists a $C^2$ \textbf{compact} embedded submanifold $\symcal{N}\subseteq\R^d$ such that $f(p_i)\in\symcal{N}$ then there exists $\epsilon_0=\epsilon_0(n, \symcal{N})$ such that if $\epsilon<\epsilon_0$ then we can choose $\tilde{f}$ such that $\im\tilde{f}\subseteq\symcal{N}$.
\end{lemma}
The proof is left to the reader as an exercise. With a slight abuse of notation let $P_{i+1}$ be such extension, then we get $\abs{P_{i+1}(x)-P_{i+1}\ton{p_{i+1, a}}}<C\delta$ whenever $\abs{x-p_{i+1, a}}<2r_{i+1}$. Finally, we can finally define our quantities:
\begin{align*}
&\sigma_{i+1}(x)\eqdef x - \sum_{p_{i+1, a}\in E_{i+1}}\phi_{i+1, a}(x)\pi^\perp_{P_{i+1}(x)}\ton{x-p_{i+1, a}}\\
&M_{i+1}\eqdef\sigma_{i+1}\ton{M_i}
\end{align*}
where $\phi_{i+1, a}$ is a unit partition over $\B{3r_{i+1}/2}{E_{i+1}}$ with $\supp\phi_{i+1, a}\subseteq\B{2r_{i+1}}{p_{i+1, a}}$.

Clearly, $\sigma_{i}$ is the identity on $\R^n\setminus\B{2r_i}{E_{i}}$ and so $M_{i}\setminus\B{2r_{i}}{E_{i}}=M_{i-1}\setminus\B{2r_i}{E_i}$. We will now prove that there exists $C^\infty$ functions $\fun{g_{ia}}{D_{ia}\subseteq\B{2r_i}{p_{ia}}\cap L_{p_{ia}, 8r_i}}{V^\perp_{p_{ia}, 8r_i}}$ such that $M_i\cap\B{2r_i}{p_{ia}}$ is the graph of $g_{ia}$ and
\begin{gather}
\sup_{x\in D_{ia}}\abs{g_{ia}(x)}+r_i\sup_{x\in D_{ia}}\abs{\nabla g_{ia}(x)}\leq \gamma_n\delta r_i\label{g estimate}
\end{gather}
where $\gamma_n\geq 1$ is a constant that only depends on $n$, in particular it does not depend on $i$.

Since $M_0=L_{0, 1}$, we can set $g_{00}\equiv 0$. Assume that for some $i\geq 0$ we have already found $g_{ia} \forall a$ and proved that $M_i$ is smooth, then we have for each $a_0$
\begin{gather}\label{sigma deco}
\begin{split}
\sigma_{i+1}(x)-x= &-\sum_{p_{i+1, a}\in E_{i+1}}\phi_{i+1, a}(x)\pi^\perp_{P_{i+1}\ton{p_{i+1, a_0}}}\ton{x-p_{i+1, a}}\\
&+\sum_{p_{i+1, a}\in E_{i+1}}\phi_{i+1, a}(x)\ton{\pi^\perp_{P_{i+1}\ton{p_{i+1, a_0}}}-\pi^\perp_{P_{i+1}(x)}}\ton{x-p_{i+1, a}}
\end{split}
\end{gather}
and if we assume the existence of $g_i$ then we can prove that
\begin{gather}
\abs{\pi^\perp_{P_{i+1}\ton{p_{i+1, a}}}\ton{x-p_{i+1, a}}}\leq C\delta\ton{1+\gamma}r_{i+1} \quad\text{if } x\in\B{2r_{i+1}}{p_{i+1, b}}\cap M_i, \abs{p_{i+1, a}-p_{i+1, b}}<6r_{i+1}\,.\label{formula 1}
\end{gather}

Next, since $\B{r_{i+1}/2}{p_{i+1, a}}$ are all disjoint there exists only a finite number of indices $a$ such that $x\in\B{2r_{i+1}}{p_{i+1, a}}$, and that number is bounded above by a constant depending only on $n$. We can then apply both \eqref{formula 1} and the previous estimate on $\abs{P_{i+1}(x)-P_{i+1}(p_{i+1, a})}$ to \eqref{sigma deco} and get a ``weaker estimate'' in the form
\begin{gather*}
\abs{\sigma_{i+1}(x)-x}\leq C\delta(1+\gamma)r_{i+1}\quad\forall x\in\B{2r_{i+1}}{E_{i+1}}\cap M_i\,.
\end{gather*}

This estimate alone is too weak for our purposes because we would be able only to prove that $\sup_{x\in D_{ia}}\abs{g_{ia}(x)}+r_i\sup_{x\in D_{ia}}\abs{\nabla g_{ia}(x)}\leq \ton{\gamma_n}^i\delta r_i$ instead of \eqref{g estimate}. We need the following result to improve our estimate:

\begin{lemma}[Squash lemma]
There exists a dimensional constant $\epsilon_0$ depending only on $n$ such that if $p\in\R^n$, $0<\epsilon<\epsilon_0$, $\rho>0$ and $V\in\grass{\R^n}{k}$ such that
\begin{gather*}
\sigma(x)\eqdef p+\pi_V(x-p)+e(x)\\
\abs{e(x)}+\rho\abs{\nabla e(x)}\leq \epsilon\rho
\end{gather*}
for every $x\in\B{3\rho}{p}$, then for every $g\in C^1\ton{(p+V)\cap\B{3\rho}{p}, V^\perp}$ such that $\abs{g}+\rho\abs{\nabla g}\leq\rho$ the set
\begin{gather*}
\sigma\ton{\iset{x+g(x)}{x\in (p+V)\cap\B{3\rho}{p}}\cap\B{3\rho}{p}}
\end{gather*}
is still the graph of another function $\hat{g}\in C^1\ton{U, V^\perp}$ where
\begin{gather*}
(p+V)\cap\B{\frac{11}{4}\rho}{p}\subseteq U\subseteq p+V\\
\abs{\hat{g}}+\rho\abs{\nabla \hat{g}}\leq 4\epsilon \rho\text{ on }(p+V)\cap\B{\frac{11}{4}\rho}{p}\,.
\end{gather*}
\end{lemma}

Indeed, for $\delta$ sufficiently small, for every $a_0$ the quantity
\begin{gather*}
\begin{split}
e_{i+1, a_0}(v)\eqdef& \sigma(v+p_{i+1, a_0})-p_{i+1, a_0}-\pi_{P_{i+1}\ton{p_{i+1, a_0}}}(v)\\
=&-\sum_{p_{i+1, a}\in E_{i+1}}\phi_{i+1, a}(v+p_{i+1, a_0})\pi^\perp_{P_{i+1}\ton{p_{i+1, a_0}}}\ton{p_{i+1, a_0}-p_{i+1, a}}\\
&-\sum_{p_{i+1, a}\in E_{i+1}}\phi_{i+1, a}(v+p_{i+1, a_0}) \ton{\pi^\perp_{P_{i+1}(v+p_{i+1, a_0})} -\pi^\perp_{P_{i+1}\ton{p_{i+1, a_0}}}}\ton{x+p_{i+1, a_0}-p_{i+1, a}}
\end{split}
\end{gather*}
satisfies squash lemma's assumptions, therefore we can apply it a finite number of times with different centers and radiuses to finally prove \eqref{g estimate} with a constant $\gamma$ independent of $i$. Moreover, \eqref{g estimate} together with $\symcal{S}'\subseteq\B{r_i}{E_i}$, the very definition of $M_i$ and $M_i\setminus\B{2r_i}{E_i}=M_{i-1}\setminus\B{2r_i}{E_i}$ will lead to
\begin{gather*}
M_i\cap\B{1+\frac{r_i}{2}}{0}\subseteq\B{C\delta r_i}{\symcal{S}}
\end{gather*}

The proof is not yet finished. We now need to prove that the sequence
\begin{gather*}
\tau_i\eqdef\left.\sigma_i\circ\sigma_{i-1}\circ\dotsb\circ\sigma_0\right|_{L_{0, 1}}
\end{gather*}
is a sequence of $C^\infty$ diffeomorphisms (from $L_{0, 1}$ to $M_{i}$) that converges uniformly into an homeomorphism $\tau$ with values in a closed subset $M$.

Uniform convergence is not a big problem: by \eqref{sigma deco} we indeed have for every $i\in\N_0$
\begin{gather*}
\abs{\tau_i(x)-\tau_{i-1}(x)}\leq C\delta\xi^i
\end{gather*}
for $0<\xi<1$ constant. Thus $\abs{\tau(x)-x}\leq C\delta$ and since
\begin{gather*}
\ton{1-C\delta}\abs{x-y}\leq\abs{\sigma_i(x)-\sigma_i(y)}\leq \ton{1+C\delta}\abs{x-y},
\end{gather*}
with $C$ depending only by the dimension, we will get
\begin{gather}\label{iter estimate}
\abs{\tau_i(x)-\tau_i(y)}\leq\ton{1+C\delta}^i\abs{x-y}
\end{gather}
and
\begin{gather*}
\abs{\tau_i(x)-\tau_{i-1}(x)}\leq C\delta r_i
\end{gather*}
which lead to
\begin{gather}
\abs{\tau(x)-\tau(y)}\leq r_i+\ton{1+C\delta}^i\abs{x-y}
\end{gather}
for every $i$ when $\delta$ is sufficiently small.

In order to improve the last inequality into an H\"older-type estimate we need to find a suitable value for $j$ which depends on the chosen exponent $0<\alpha<1$. Provided $0<\abs{x-y}<1/2$ we claim that there exists $i_\alpha\in\N_0$ such that
\begin{gather}
r_{i_\alpha}\leq \abs{x-y}^\alpha\label{holder 1}\\
\ton{1+C\delta}^{i_\alpha}\leq \abs{x-y}^{\alpha-1}\label{holder 2}
\end{gather}
The previous two estimates are concurrent, therefore it is not totally trivial to state that such integer always exists. In order to exist, the following closed interval
\begin{gather*}
I_{\alpha, \delta}\eqdef\left[\frac{\alpha}{\ln 8}\ln\ton{\frac{1}{\abs{x-y}}}, \frac{1-\alpha}{\ln\ton{1+C\delta}}\ln\ton{\frac{1}{\abs{x-y}}}\right]
\end{gather*}
must always contain at least one integer. But by assumption $\ln\abs{x-y}^{-1}\geq \ln 2>0$ and $1-\alpha>0$, therefore we can always find $\delta_\alpha$ (depending on $\alpha$ and $n$) such that $I_{\alpha, \delta}$ contains at least one integer for every $0<\delta<\delta_\alpha$.

In a similar fashion we also get the reverse inequality, and Reifenberg's theorem is thus proved.

\begin{remark}
 The proof of Reifenberg's theorem is clearly not unique, for example a different approach was used in \cite{Naber_Park}.

 We will not discuss in detail all possible different approaches, but limit ourselves to the following comment on the proof presented in these lecture notes: the approximating manifolds $M_i$ built before were not ``canonical'', in the sense they actually depend on the $r_i$ net $\cur{p_i}$ used in the proof. While this does not invalidate the proof, it is worth observing that one might reasonably expect the ``best possible'' approximating manifolds $M_i$ to be uniquely determined by the set $S$ (and the scale $r_i$). This more canonical approach turns out to be more technical, and does not actually give any improvement on classical Reifenberg's theorem, but it might be necessary in order to prove more borderline refined results.

\end{remark}

\section{Lipschitz extensions}
% !TeX root = WestlakeLectureNotes.tex
A natural question is whether or not Reifenberg's theorem can be pushed to $\alpha=1$. The main obstacle in this direction inside the proof of Reifenberg's theorem lies in \eqref{iter estimate}: the Lipschitz constant in that estimate depends on $i$ and will become arbitrarily large, therefore to get an uniform estimate with a constant that does not depend on $i$ we should pay penance, and in this case the penance is reducing exponent $\alpha$ from $1$ to anything strictly less than $1$. However, the question remains: is there a real obstruction or just a technical one in \eqref{iter estimate}?

The answer is unfortunately yes, or at least if we do not want to add additional constraints to the initial statement. A classical example of this (see for example \cite{davidtoro}, \cite[section 4.13]{mattila} or \cite[Example 5.2]{ENV_HB}) is the snowflake construction.

\vspace{5mm}

\begin{wrapfigure}{r}{45mm}
\begin{center}
 \begin{tikzpicture}[]
  \draw decorate{
       (0,0) - +(0:4)  };
\end{tikzpicture}

\vspace{2mm}
\begin{tikzpicture}[decoration=Koch snowflake]
  \draw decorate{
       (0,0) -- ++(0:4)  };
\end{tikzpicture}
\vspace{2mm}

\begin{tikzpicture}[decoration=Koch snowflake]
  \draw decorate{ decorate{
       (0,0) -- ++(0:4)  }};
\end{tikzpicture}
\vspace{2mm}

\begin{tikzpicture}[decoration=Koch snowflake]
  \draw decorate{decorate{ decorate{
       (0,0) -- ++(0:4)  }}};
\end{tikzpicture}
\end{center}
\end{wrapfigure}

\begin{figure}
\includegraphics[scale=0.8]{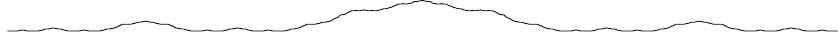}
\caption{Snowflake with $\eta=1/9$. It is still purely $1$-unrectifiable.}\label{snow white}
\end{figure}

\subsection{Snowflake: failure for bi-Lipschitz}
In the Euclidean $\R^2$, consider the one dimensional segment $I_0=[0,1]\times\{0\}$, and replace its middle section $M_0=[1/3,2/3]\times \{0\}$ with the upper part of the isosceles triangle with base $M_0$ and height $\eta \Hms 1(M_0)$, with $\eta\leq \sqrt 3 /2$. The resulting curve is denoted by $I_1$. By induction, we can repeat this construction on each of the straight segments of $I_1$ to obtain $I_2$, and so on. It is clear from the construction that the Hausdorff distance between $I_k$ and $I_{k+1}$ is smaller than $3^{-k}\eta$, and thus we can define a limit $I_\infty$. On the right we sketch the construction for the first few steps of the standard snowflake (with parameter $\eta=\sqrt 3 /2$).

It is easy to see that all of the sets $I_\infty(\eta)$ satisfy the assumptions of Reifenberg's original theorem \ref{th_Reif_standard} with parameter $c\eta$, and it is equally clear that if $\eta>0$, then the length $\Hms 1\ton{I_\infty(\eta)}=\infty$. Indeed, since $I_\infty$ is connected we have 
\begin{gather*}
\begin{split}
\Hms{1}\ton{I_\infty(\eta)}\geq \Hms{1}\ton{I_k(\eta)}=&\frac{2+\sqrt{1+4\eta^2}}{3}\Hms{1}\ton{I_{k-1}(\eta)}\\
=&\ton{\frac{2+\sqrt{1+4\eta^2}}{3}}^k\\
\to &+\infty
\end{split}
\end{gather*}
This shows that, without additional assumptions, Reifenberg's original theorem \ref{th_Reif_standard} cannot be pushed to obtain a bi-Lipschitz equivalence.

\vspace{5mm}
Let's keep analyzing this example, with the aim of having a better understanding of what conditions we need to impose on $S$ in order to obtain bi-Lipschitz estimates.
An interesting observation is that if in the snowflake construction we replace the fixed parameter $\eta$ with a variable parameter $\eta_k$, then
\begin{gather*}
\begin{split}
\Hms{1}\ton{I_k(\eta)}=&\frac{2+\sqrt{1+4\eta^2_k}}{3}\Hms{1}\ton{I_{k-1}(\eta)}\\
=&\prod_{j=1}^{k}\frac{2+\sqrt{1+4\eta^2_j}}{3}\\
\approx & \sum^{k}_{j=1}\eta_j^2
\end{split}
\end{gather*}
and it is not hard to verify that the length of $I_\infty(\cur{\eta_k)}$ is finite if and only if $\sum \eta_k^2$ is finite. More than just a counterexample, this provides a trace for understanding what extra condition we can put on Reifenberg flat set to upgrade $C^{0,\alpha}$ equivalence to bi-Lipschitz, or maybe just something preserving volume estimates and rectifiability. In the next section we will go deeper on this very interesting condition.

\begin{remark}
 We end this subsection by remarking that the snowflake construction, albeit old, is still being actively investigated. For example, the recent preprint \cite{Zoltan} deals with multifractal properties of snowflakes and related constructions.
 \end{remark}

\subsection{Bi-Lipschitz Reifenberg}
The snowflake example in previous section showed us that Reifenberg flatness is not sufficient to get Lipshitz estimates on our mapping. Therefore, the next question is to find some geometric condition on our set that allows us to recover Lipschitz estimates, or at least to prove rectifiability.

Following and improving on \cite{toro}, In \cite{davidtoro} an abstract version of the Reifenberg theorem is proved, in which the Reifenberg flatness is replaced by a ``coherent family of balls and planes'' $\cur{\B{r_i}{x_{ij}}, P_{ij}}$ satisfying some continuity assumptions. Some of these assumptions are listed below:
\begin{align*}
x_{ij}\in P_{ij}\text{ and }\abs{x_{ij}-x_{ik}}\geq r_i \qquad &\text{ if }j\neq k\\
\rhdist{P_{ij}}{P_{ik}}{64 r_i}{x_{ij}}\leq\epsilon \qquad &\text{ if }\abs{x_{ij}-x_{ik}}\leq 64r_i\\
\rhdist{P_x}{P_{ik}}{64}{x}\leq\epsilon \qquad &\text{ if }x\in M_0, \abs{x-x_{ij}}\leq 2\\
\rhdist{P_{ij}}{P_{i+1, k}}{16 r_i}{x_{ij}}\leq\epsilon \qquad &\text{ if }\abs{x_{ij}-x_{i+1, k}}\leq 2r_i
\end{align*}
with $M_0$ a smooth $n$-dimensional surface and $P_x$ a plane containing $x\in M_0$. These assumptions are very generic, but they give us a more precise hint on what is missing for Lipschitzianity: 
\begin{theorem}[David, Toro, \cite{davidtoro}]
If $\cur{\B{r_i}{x_{ij}}, P_{ij}}$ is a coherent family of balls and planes, then for every $i$ and every $y\in\bigcup_{j}\B{8r_i}{x_{ij}}$ we define the quantity
\begin{gather}\label{sum def}
\begin{split}
\xi_i(y)\eqdef\max\bigg\{& \sup\iset{\rhdist{P_{ij}}{P_{ik}}{r_i}{x_{ik}}}{y\in\B{8r_i}{x_{ij}}\cap\B{9r_i}{x_{ik}}},\\
&\sup\iset{\rhdist{P_{ij}}{P_{i-1,k'}}{r_{i-1}}{x_{i-1, k'}}} {y\in\B{8r_i}{x_{ij}}\cap\B{9r_i}{x_{i-1, k'}}}\bigg\}
\end{split}
\end{gather}

Then, the following summability condition
\begin{gather*}
\sup_{x\in M_0}J(x)\eqdef\sup_{x\in M_0}\sum_{i=0}^{+\infty}\xi_i\ton{\tau_i(x)}^2<+\infty
\end{gather*}
implies that $\tau$ is a Lipschitz function.
\end{theorem}
The key tool of this result is to replace the broad estimate \eqref{iter estimate} with
\begin{gather}\label{L2 estimate}
\begin{split}
\abs{\tau_i(x)-\tau_i(y)}\leq&\ton{1+C\delta}\abs{x-y}\prod_{\substack{0\leq j <i\\ z_j\in\bigcup_k\B{8r_j}{x_{jk}}}}\ton{1+C\xi_j\ton{z_j}^2}\\
\leq &\ton{1+C\delta}\abs{x-y}\ton{1+C\sum_{\substack{0\leq j <i\\ z_j\in\bigcup_k\B{8r_j}{x_{jk}}}}\xi_j\ton{z_j}^2}
\end{split}
\end{gather}
for a suitable sequence of points $z_j$. In this way, we immediately obtained the desired (bi-)Lipschitz estimates for $\tau$, without the \hol loss in we saw in \eqref{holder 1}--\eqref{holder 2}. If we look better at the definition of $J(x)$, we notice that the boundedness of $J$ means not only that the planes $P_{ij}$ vary continuously, but squares of their variations are summable with respect to an exponentially decaying sequence of radia.

The quantities defined in \eqref{sum def} are not always easy to use, therefore in many application we usually derive a bound on $J(x)$ from other terms. The earlier version of this theorem in \cite{toro} is actually easier to understand. In order to introduce it, let's define
\begin{align*}
\vartheta(S, x,r)=&\inf_{V\in\agrass{\R^n}{k}} \rhdist{S}{V}{r}{x}\, ,\\
\Theta(S, r)=&\sup_{x\in \B 1 0} \vartheta(x,r)\, .
\end{align*}
then we can state another bi-Lipschitz version of Reifenberg's theorem:
\begin{theorem}[\cite{toro}]
There exists a $\delta(m)>0$ such that if
\begin{gather}\label{finite summab}
\int_0^1 \frac{\Theta(S, r)^2}r\,dr<\delta^2\leq \delta^2(m)\, ,
\end{gather}
then $S\cap \B 1 0$ is bi-Lipschitz equivalent to $\B 1 0 \subset \R^k$, with biLipschitz constant $\leq 1+C\delta^2$\, .
\end{theorem}
\begin{proof}[Sketch of the proof]
First to all, notice that if $0<s\leq r$ then $\rhdist{S}{V}{s}{x}\leq C\rhdist{S}{V}{r}{x}$ since $V$ is an affine subspace and $S$ is $\delta$-Reifenberg flat for sufficiently small $\delta$, thus
\begin{gather*}
\vartheta(S, x, s)\leq C\frac{r}{s}\vartheta(S, x, r)\\
\Theta(S, s)\leq C\frac{r}{s}\Theta(S, r)
\end{gather*}

Moreover, if we set $r_i\eqdef 2^{-i}$ then
\begin{gather}\label{1r into sum}
\int_{0}^{1}\frac{\Theta(S, r)^2 }{ r } \, dr = \sum_{i=0}^{+\infty} \int_{r_{i+1}}^{r_i} \frac{\Theta(S, r)^2}{r} \, dr\leq C\sum_{i=0}^{+\infty}\Theta\ton{S, r_i}^2\ton{\ln r_i-\ln r_{i+1}} =C\sum_{i=0}^{+\infty}\Theta\ton{S, r_i}^2 .
\end{gather}
In a similar fashion we get the opposite inequality, thus $\int_{0}^{1}\frac{\Theta(S, r)^2}{r} \, dr$ is finite if and only if the quantity $\sum_{i=0}^{+\infty}\vartheta\ton{S, x, r_i}^2$ is finite uniformly in $x$, and their values are comparable (with respect to a dimensional constant).

For $\delta$ sufficiently small, we can define a function very similar to $\xi_i$ in \eqref{sum def}, which in turn can be controlled by $\vartheta(S, \cdot, r_i)$, and finally proving the Lipschitz estimate with \eqref{L2 estimate}.
\end{proof}
\begin{remark}
The $\delta$-Reifenberg flatness alone is not sufficient to get \eqref{finite summab}. Indeed, for every $r_0>0$ we have
\begin{gather*}
\int_0^1 \frac{1}{r} \Theta(r)^2\,dr\leq \delta\int_{r_0}^{1}\frac{dr}{r}=-\delta^2\ln r_0\to +\infty\text .
\end{gather*}
Even if the Reifenberg flatness is not sufficient, notice that ``something just a bit more that the Reifenberg flatness'' such as
\begin{gather*}
\rhdist{S}{L_{x, r}}{r}{x}\leq\delta r^\alpha,
\end{gather*}
for any $\alpha>0$, is sufficient for the finiteness of that integral. Notice that this ``something more'' is automatically achieved \emph{locally} by $C^{1, \alpha}$ submanifolds.
\end{remark}

\subsection{Holes}

\begin{figure}
\includegraphics[scale=1.0]{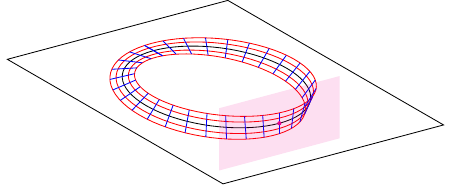}
\caption{Mobius strip with best approximation planes at different scales.}\label{mobius}
\end{figure}

In the definition of $\delta$-Reifenberg flatnees, the two-sided Hausdorff distance $\rhdist{S}{V}{r}{x}$ is used. Thus, $\delta$-Reifenberg flatnees not only implies that the surface $S$ is very near to the affine plane $V$, but also that each point in $V$ is in turn very near to $S$. In particular, for each $y\in V\cap \B r x$, there must exist a point $y'\in S\cap \B r x$ such that $d(y,y')\leq \delta r$.

Notice for instance that if $S$ is a closed proper subset of $V$, something resembling $S=V$ ``with some holes'', then $S$ is not $\delta$-Reifenberg flat. Figure \ref{surf with holes} is an example of such set with dimension $1$. This easy example suggests that maybe the $\delta$-Reifenberg flat condition could be relaxed to a one-sided condition. For this reason, one might want to define the one-sided Hausdorff distance
\begin{gather*}
\beta^\infty_k(S, x, r)\eqdef\inf_{L_{x,r}\in\agrass{\R^n}{k}}\sup_{y\in S\cap\B{r}{x}}\frac{\dist\ton{y, L_{x, r}\cap\B{r}{x}}}{r}\, ,
\end{gather*}
and we define
\begin{definition}
A set $S\subseteq\R^n$ is said to be $k$-dimensional \emph{one-sided} $\delta$\emph{-Reifenberg flat} on $\B{1}{0}$ if and only if and only if for every $2\geq r>0$, $x\in S\cap\B{2}{0}$ we have $\beta^\infty_k\ton{S, x, r}\leq\delta$.
\end{definition}

One would be tempted to say that a version of Reifenberg theorem holds with this definition as well. In particular, it sounds reasonable that if $S$ is one-sided $\delta$-Reifenberg flat, then $S\cap \B 1 0$ is \textit{contained} in a graph of a \hol continuous function. This unfortunately is false for topological reasons, as explained in \cite[Counterexample 12.4]{davidtoro}, where the authors define the set $S$ as a M\"obius strip
\begin{gather*}
S\eqdef\iset{\ton{\ton{d+t\cos\frac{\theta}{2}}\cos\theta, \ton{d+t\cos\frac{\theta}{2}}\sin\theta, t\sin\frac{\theta}{2}}}{\theta\in[0, 2\pi], t\in[-w, w]}
\end{gather*} 
with very small width $w$ compared to its diameter $d$ (figure \ref{mobius}).

Indeed for fixed $\delta>0$, if $r \geq w/\delta$ then we immediately get
\begin{gather*}
\beta_2^\infty(S, v_0, r)\leq\sup_{v\in S\cap\B{r}{v_0}}\frac{\dist\ton{v, L\cap\B{r}{v_0}}}{r}\leq \frac{w}{r}\leq\delta 
\end{gather*}
where $L$ is the $xy$-plane in $\R^3$. If instead $r<w/\delta$ then, since $S$ is a compact smooth embedded submanifold of $\R^3$ with boundary, there exists $C>0$ (depending on the derivative of the normal vector of $S$) such that provided $w<C\delta^2$ and $r<w/\delta$ we have $\beta_2^\infty(S, v_0, r)\leq\delta$ (see example \ref{exp embedded}).

If by contraddiction $S$ is entirely contained in the graph $\Gamma$ of a continuous map defined on a open (connected) subset of $\R^2$, then $\Gamma$ is homeomorphic to an open connected subset of $\R^2$, and so it would induce on the interior of $S$ a ``topological orientation'' intended as a unique and continuous way to induce an orientation on the vertices of arbitrary nondegenerate triangles in $S$. Clearly, such orientation cannot be defined on a M\"obius strip, therefore $S$ is not contained in $\Gamma$.

\begin{figure}
\begin{tikzpicture}[scale=0.66]
\draw[red,thick] (0, -0.1) -- (0, 0.1);
\draw[very thin] (0, 0) circle[radius=1.5];
\draw[thick] (-3, 0) -- (-1.7, 0) (1.7, 0) -- (3, 0);
\draw[very thin] (0, 0) circle[radius=2.5];
\end{tikzpicture}
\caption{Tilting control: the best line at the smaller scale is vertical, at the larger scale is horizontal.}\label{tilt control}
\end{figure}
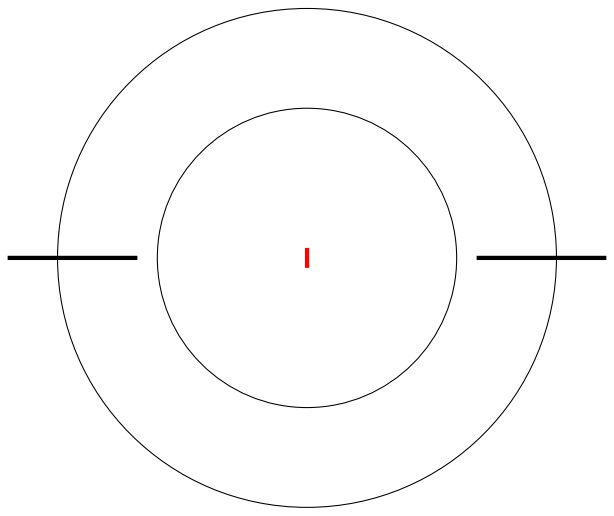

\vspace{5mm}
Thus we see that the one sided condition behaves differently than the two-sided one, or in other words, the presence of holes changes the picture significantly. Technically, what fails in the proof of Reifenberg theorem is the tilting control of the approximating planes at different scales. Figure \ref{tilt control} gives an easy example of why Lemma \ref{lemma_tilting_classical} fails.

In this example, the best approximating line at the larger scale is horizontal, while when considering the smaller scale the best line quickly tilts to vertical, and this disrupts the continuity of the best approximating lines.

\vspace{5mm}
In \cite{davidtoro} the authors successfully get a sufficient condition for a one-sided Reifenberg flat set to be \emph{contained} in the graph of an H\"older function. This condition introduces several ``tilting controls'' for the best approximating spaces, both with the same scale and with different scales. These controls are given by default when the set is Reifenberg flat, but they must be explicitly specified when dealing with the one-sided Reifenberg flatness as the M\"obius strip example show.

Here there is a slightly simplified version of the Reifenberg theorem for sets with holes in \cite[Theorem 12.28]{davidtoro}. Their original statement also works when $M_0$ is a smooth sufficiently flat manifold and not necessarily an affine subspace.
\begin{theorem}[Reifenberg with holes]\label{reifenberg holes}
Let $\delta>0$, $S\subseteq\R^n$ and $M_0\in\agrass{\R^n}{k}$ such that
\begin{gather*}
\dist\ton{x, M_0}\leq \delta \ \forall x\in S.
\end{gather*}

Assume that for every $i\in\N_0$ and every $x\in S$ there exists $L_{x, i}\in\agrass{\R^n}{k}$ such that for every $i\in\N_0$
\begin{enumerate}
\item $x\in L_{x, i}$;
\item $\rhdist{L_{x, i}}{L_{y, i}}{64r_i}{x}\leq\delta$ for every $x, y\in S$ with $\abs{x-y}\leq 64r_i$;
\item $\rhdist{L_{x, i}}{L_{x, {i+1}}}{r_i}{x}\leq\delta$ for every $x\in S$;
\item $\rhdist{L_{x, 0}}{M_0}{64}{x}\leq\delta$ for every $x\in S$ with $\dist\ton{x, M_0}\leq 2$.
\end{enumerate}

Then there exist $\delta_0=\delta_0(n, k)>0$, $C=C(n, k)>0$ such that if $\delta<\delta_0$ then there exists a bijective map $\fun{g}{\R^n}{\R^n}$ such that $g(x)=x$ when $\dist(x, S)\geq 12$, $\abs{g(x)-x}\leq C\delta$ globally in $\R^n$, $g\ton{M_0}$ is $C\delta$-Reifenberg flat and contains $S$, and
\begin{gather*}
\frac{1}{4}\abs{x-y}^{1+C\delta}\leq\abs{g(x)-g(y)}\leq 3\abs{x-y}^{1-C\delta}
\end{gather*}
if $\abs{x-y}\leq 1$.

If in addition we have $\sup_{x\in S}J(x)=M<+\infty$ where
\begin{gather*}
J(x)\eqdef\sum_{i=0}^{+\infty}\qua{\rhdist{L_{x, i}}{L_{x, i+1}}{r_i}{x}+\sup_{y\in S\cap\B{35 r_i}{x}}\rhdist{L_{x, i}}{L_{y, i}}{r_i}{x}}^2
\end{gather*}
then there exists $C'=C'\ton{n, k, M}>1$ such that
\begin{gather*}
\frac{1}{C'}\abs{x-y}\leq \abs{g(x)-g(y)}\leq C'\abs{x-y}
\end{gather*}
globally for every $x, y\in\R^n$.
\end{theorem}
Still, notice again that we need to explicitly enforge the continuity of $L_{x, i}$ both at the same scale and at different scales. Additionally, this theorem is more \emph{discrete} in nature because it replaces a more geometric assumption as the Reifenberg flatness with assumptions on each single point and on hot they interact with their neighbours.

\section{Other generalizations of Reifenberg theorems}
% !TeX root = WestlakeLectureNotes.tex
\subsection{Jones' beta numbers and \texorpdfstring{$L^2$}{L2} estimates.}
The M\"obius strip shows that one sided Reifenberg conditions are not enough to preserve the topology of a plane. However, that is clearly not a counterexample to $S$ being simply rectifiable with uniform measure bounds. In this section, we investigate this direction.

Considering again Figure \ref{tilt control}, we can hope that ``tilting problems'' might happen only if there are ``big holes'', which helps with measure estimates. This turns out to be true, in the sense that (roughly speaking) one has the following dichotomy: either we have tilting control for $S$ around $\B r x$ (as in Lemma \ref{lemma_tilting_classical}), or $S\cap \B r x$ is concentrated around something looking at least $1$ dimension less that the original set $S$. This remark about ``codimension gain'' in sets with holes will be useful in several generalizations of the Reifenberg theorem requiring just one-sided Reifenberg flatness without extra assumptions.

However, our definition of one-sided Reifenberg flatness does not detect these differences in mass because it is an $L^\infty$-kind estimate. It is handy to have a different way to measure the flatness of a set that keeps in account its mass.

\subsection{\texorpdfstring{$L^2$}{L2} Jones' \texorpdfstring{$\beta$}{b}-numbers}
If we set for every $r>0$, $L\in\agrass{\R^n}{k}$ the following quantity
\begin{gather*}
Z_{r, L}(y)\eqdef\frac{\dist\ton{y, L}}{r}
\end{gather*}
then we will have $\beta^\infty_k(S, x, r)=\inf_{V\in\agrass{\R^n}{k}}\sup_{y\in S\cap\B{r}{x}}\abs{Z_{r, V}(y)}$. An interesting question is what happens if we replace the supremum norm with another norm to weaken (or strengthen) the assumptions of Reifenberg's theorem. For example, we can use the $L^2$ norm with respect to a Radon measure $\mu$ and get the so-called \emph{Jones' beta numbers}:
\begin{gather}\label{Jones number}
\begin{split}
\beta_{k}(\mu, x, r) \eqdef& \inf_{L\in\agrass{\R^n}{k}}\sqrt{r^{-k}\int_{\B{r}{x}}Z_{r, L}(y)^2\, d\mu(y)}\\
= &\inf_{L\in\agrass{\R^n}{k}}\sqrt{r^{-k-2}\int_{\B{r}{x}}\dist(y, L)^2\, d\mu(y)}
\end{split}
\end{gather}
and $\beta_k(S, x, r)\eqdef\beta_k\ton{\left.\Hms{k}\right|_S, x, r}$. These numbers, as you can see from the definition, measure how much in $L^2$ sense a Radon measure $\mu$ differs from being in the form $\left.\Hms{k}\right|_L$ on the ball $\B{r}{x}$, which curiously connects to the very definition of ``approximate tangent space'' for a Radon measure.

\vspace{5mm} Moreover, using the $L^2$ norm, and not just any other $L^p$ norm, has other useful benefits, coming from the fact that $L^2$ is an \emph{Hilbert space}. Assume $\mu\ton{\B{r}{x}}>0$ for some $x\in\R^n$, $r>0$, then let
\begin{gather}
m_{x, r}\eqdef\frac{1}{\mu\ton{\B{r}{x}}}\int_{\B{r}{x}}y\,d\mu(y)\notag\\
\begin{aligned}
B\qua{\nu, \eta}\eqdef &\int_{\B{r}{x}}\ton{\ton{y-m_{x, r}}\cdot\nu}\ton{\ton{y-m_{x, r}}\cdot\eta}\, d\mu(y)\\
=&\int_{\B{r}{x}}\ton{\ton{y-m_{x, r}}\cdot\nu}y\cdot\eta\, d\mu(y)
\end{aligned}\label{B bilin def}
\end{gather}
for every $\nu, \eta\in\R^n$. Clearly $B$ is a symmetric bilinear semidefinite positive function, therefore we can find an orthonormal basis $\nu_i$ of $\R^n$ such that $B\qua{\nu_i, \nu_j}=\lambda_i\delta_{ij}\geq 0$.

We will show that in this language $\beta$ has the easy representation:
\begin{gather*}
\beta_k\ton{\mu, x, r}=\sqrt{r^{-k-2}\ton{\lambda_1+\lambda_2+\dotsb+\lambda_{m-k}}}\, .
\end{gather*}
Even if at this point this observation is simply a nice remark, when applying Reifenberg theorems to GMT situations, this trick proves to be very handy for sharp estimates.

In order to show this, assume for simplicity that $\lambda_i\leq \lambda_{i+1}$. Choose any point $p\in\R^n$, any orthonormal basis $v_1, v_2, \dotsc, v_n$ of $\R^n$ and some scalars $\alpha_{ij}\in\R$ such that
\begin{gather*}
v_i=\sum_{j=1}^{m}\alpha_{ij}\nu_j\qquad\forall i=1, \dotsc, n
\end{gather*}
and a vector subspace $V\in\grass{\R^n}{k}$ generated by the first $k$ vectors of the previous basis $v_1, v_2, \dotsc, v_k$. The idea is to find suitable $p$ and $v_1, v_2, \dotsc, v_n$ so that the affine subspace $p+V$ minimizes the integral in the definition of $\beta_{k}$.

Then
\begin{multline*}
\int_{B_r(x)}\dist\ton{y, p+V}^2\, d\mu(y)=\sum_{i=k+1}^{n}\int_{B_r(x)}\abs{(y-p)\cdot v_i}^2\, d\mu(y)\\
\geq \sum_{i=k+1}^{n}\int_{B_r(x)}\abs{(y-m_{x, r})\cdot v_i}^2\, d\mu(y)=\sum_{i=k+1}^{n}B\qua{v_i, v_i}
\end{multline*}
since the center of mass is the point that minimizes the variance of any probability measure. Therefore, we can set $p\eqdef m_{x, r}$. Next, we have
\begin{gather*}
\sum_{i=k+1}^{n}B\qua{v_i, v_i}=\sum_{i=k+1}^{n}\sum_{j=1}^{n}\lambda_j\alpha_{ij}^2=\sum_{j=1}^{n}\lambda_j\dist\ton{\nu_j, V}^2
\end{gather*}
with the assumptions
\begin{gather*}
\sum_{j=1}^{n}\dist\ton{\nu_j, V}^2=n-k\\
\dist\ton{\nu_j, V}\leq 1
\end{gather*}
since $\nu_j$ is itself an orthonormal basis. By a simple convexity argument and since $\lambda_i$ are nondecreasing the optimal subspace $V$ is exactly $\vecspan\{\nu_{n-k+1},$ $\nu_{n-k+2},$ $\dotsc, \nu_n\}$ and so
\begin{gather}\label{beta eigenv}
\beta_k\ton{\mu, x, r}=\sqrt{r^{-k-2}\ton{\lambda_1+\lambda_2+\dotsb+\lambda_{n-k}}}.
\end{gather}

This formula connects the geometric properties of $\mu$ (its ``flatness'') with the eigenvalues of a bilinear form defined through integration. This correspondence is crucial in several application of the ``Rectifiable-Reifenberg'' theorem, which we are now ready to state.

\subsection{Rectifiable-Reifenberg theorems and other generalizations}

\begin{theorem}[Rectifiable-Reifenberg \cite{nabervaltorta}]\label{t:reifenberg_W1p}
For every $\epsilon>0$, there exists $\delta(n,\epsilon)>0$ such that the following holds. Let $S\subseteq \B{2}{0}\subseteq \R^n$ be a $\Hms{k}$-measurable subset, and assume for every $\B{r}{x}\subseteq \B{2}{0}$ with $\Hms{k}\ton{S\cap\B{r}{x}}\geq \eta_k r^k$ we have
\begin{gather}\label{L2 reifenberg flat}
\int_{0}^{r}\frac{\mathrm{Osc}(S, x, s, r)^2}{s}\,ds <\delta^2 r^{k}
\end{gather}
where
\begin{gather}\label{Osc defin}
\mathrm{Osc}(S, x, s, r)^2\eqdef\int_{S\cap\B{r}{x}}\beta_k^2\ton{S, y, s}\,d\Hms{k}.
\end{gather}

Then the following hold:
\begin{enumerate}
\item the set $S\cap\B{1}{0}$ is $k$-Ahlfors regular, more precisely for each ball $B_r(x)\subseteq B_1$ with $x\in S$ we have
\begin{gather}\label{ahlfors}
\Hms{k}\ton{S\cap\B{r}{x}}\leq (1+\epsilon)\omega_k r^k \, .
\end{gather}
where $\omega_k$ is the volume of the unit ball in $\R^k$;
\item the set $S\cap\B{1}{0}$ is locally $k$-rectifiable.
\end{enumerate}
\end{theorem}

A similar result was obtained independently by Azzam and Tolsa.

\begin{theorem}[\cite{azzam_tolsa_rect,tolsa_rect}]
A $\Hms{k}$-measurable set $S\subseteq\R^n$ is rectifiable if and only if
\begin{gather*}
\int_{0}^{1}\frac{\beta^2_k(S, x, r)}{r}\,dr <+\infty
\end{gather*}
for $\Hms{k}$-a.e. $x\in S$.
\end{theorem}

\begin{proof}[Sketch of proof of theorem \ref{t:reifenberg_W1p}]
Here we simply give a rough idea of the main points in the proof of this theorem.

As in the classical Reifenberg theorem, one builds a sequence of approximating maps of the form $\tau_i\eqdef\sigma_i\circ\sigma_{i-1}\circ\dotsb\circ\sigma_0|_{M_0}$. Clearly, \eqref{L2 reifenberg flat} is not sufficient to estimate the Lipschitz constant for $\tau_i$, but can be successfully used to control its $W^{1, p}$ norm near points \emph{with sufficient mass}, that is $\Hms{k}\ton{S\cap\B{r_i}{x}}\geq \eta_kr_i^k$.

A well-known Lusin-type approximation result states that for every $W^{1, p}$ function $f$ and every $\epsilon>0$ there exists $f_\epsilon$ Lipschitz such that $\abs{\iset{x}{f(x)\neq f_\epsilon(x)}}<\epsilon$, which implies that the image of $W^{1, p}$ functions is rectifiable, since for $p>k$, $W^{1,p}$ maps with domain contained in $\R^k$ send sets of small measure to sets of small measure, and in particular sets of measure zero to sets of measure zero (exercise).

Therefore, when we are away from holes or small pieces in $S$ the proof is very similar to the classical Reifenberg. The trickiest part indeed is when dealing with points $p_{i, a}$ on which $S$ have low mass, or $\Hms{k}\ton{S\cap\B{r_i}{p_{i, a}}}<\epsilon_nr_i^k$. Since $\Hms{k}|_S$ is a Radon measure, we have for a.e. point $x\in S$
\begin{gather*}
2^{-k}\leq \limsup_{r\to 0^+}\frac{\Hms{k}\ton{S\cap\B{r}{x}}}{\omega_kr^k}\leq 1
\end{gather*}
thus ideally if we choose $\eta_k$ sufficiently small a.e. point should have sufficient mass on some neighborhood. But for our purposes, we need to deal with them at each scale $r_i$.

We call each ball $\B{r_i}{x}$ for which $\Hms{k}\ton{S\cap\B{r_i}{x}}\geq\eta_kr_i^k$ a \emph{good ball}, whereas if $\Hms{k}\ton{S\cap\B{r_i}{x}}<\eta_kr_i^k$ then we call $\B{r_i}{x}$ a \emph{bad ball}. For each scale $r_i$, the Reifenberg construction works very well on good balls, and it is possible to prove that the portion of $S$ in each bad ball can be contained in a tubular neighborhood of something $k-1$ dimensional.

With this dimension-lowering approach, we can further control the smallness of these bad pieces of $S$ and ensure that these holes do not disturb so much the Reifenberg construction made with the good balls.
\end{proof}

With small but natural changes, this technique still works when we replace the measure $\Hms{k}|_S$ with a discrete Radon measure in the form $\mu=\sum_j \omega_ks_j^k\delta_{x_j}$ with $x_j\in\B{2}{0}\subseteq\R^n$ and $\abs{x_j-x_l}>r_j+r_l$ for $j\neq l$. In particular, the following ``discrete'' version of Reifenberg theorem holds.

\begin{theorem}[Discrete Rectifiable-Reifenberg]\label{t:reifenberg_W1p_discrete}
There exists $\delta(n)>0$ and $D_n$ such that the following holds. Let $\mu$ be a discrete measure as before, such that for every $\B{r}{x}\subseteq\B{2}{0}$ with $\mu\ton{\B{r}{x}}\geq \eta_k r^k$ we have
\begin{gather}\label{discrete L2 reifenberg flat}
\int_{0}^{r}\frac{\mathrm{Osc}(\mu, x, s, r)^2}{s}\,ds <\delta^2 r^{k}
\end{gather}
where
\begin{gather*}
\mathrm{Osc}(\mu, x, s, r)^2\eqdef\int_{\B{r}{x}}\beta_k^2\ton{\mu, y, s}\,d\mu.
\end{gather*}
Then we have the estimate $\mu\ton{\B{1}{0}}\leq D_n$ which only depends on $n$.
\end{theorem}
\begin{remark}
 Being a discrete version, rectifiability clearly has no place in this theorem, only measure bounds are sensible here. One might think that this version of Reifenberg is way less powerful than the rectifiable one introduced before, and in some sense this is true. However, in some applications it is actually important to have such a discrete version because it can be used much more easily. To be more precise, if we consider a set $S$ that apriori does not have finite $k$-dimensional Hausdorff measure, applying the Rectifiable-Reifenberg theorem is tricky. However, if we cover $S\cap \B 2 0$ by balls $\B{r_i}{x_i}$, with $r_i\geq \bar r$, then clearly the associated discrete measure $\mu$ is finite to begin with. Since the estimates obtained by this theorem are \textit{independent} of $\bar r$, then one might use this theorem to prove that $S$ is actually Ahlfors regular. At this point, applying the rectifiable Reifenberg is much easier.

\end{remark}

\subsection{Calibrations}
Another approach to prove rectifiability for a Reifenberg flat set $S$ is through \emph{calibrations}. Calibrations have been developed mainly to study minimal surfaces and the Plateau problem (given a boundary, find the surface with least length/area/volume).

\begin{definition}
Let $M$ be a smooth $n$-dimensional Riemannian manifold, a \emph{calibration} of $M$ is a (smooth) $k$-form $\omega\in\symcal{E}_c^k(M)$ such that
\begin{itemize}
\item $d\omega\equiv 0$;
\item $\omega$ has \emph{comass} at most $1$, in other words for every $x\in M$, every $\xi = \xi_1 \wedge \xi_2\wedge\dotsb\wedge\xi_k\in\Lambda_k\ton{\tspace{M}{x}}$ with $\xi_i \in \tspace{M}{x}$ and $\abs{\xi_i}=1$ we have $\langle\omega(x)|\xi\rangle\leq 1$.
\end{itemize}

Moreover, a $k$-dimensional Riemannian submanifold $S$ of $M$ with boundary is said to be \emph{calibrated by} $\omega$ if and only if the orthogonal projection of $\omega$ on $S$ is the (Riemannian) volume form of $S$, or equivalently for every $x\in S$ there exists an orientation $\vec{\tau}_x$ of $\tspace{S}{x}$ with $\abs{\vec{\tau}_x}=1$ such that $\left\langle \omega(x) \middle| \vec{\tau}_x \right\rangle = 1$.
\end{definition}
Notice that a calibrated submanifold is always oriented with orientation induced by the calibration, therefore we can integrate differential forms. Moreover, the Borel measure induced by the orthogonal projection of $\omega$ in $S$ is equal to the $k$-dimensional Hausdorff measure on $S$, therefore we have
\begin{gather*}
\Hms{k}(S)=\int_S \omega|_S
\end{gather*}

Before showing the result that connects calibrations with minimal surfaces, it is important to remark that the Plateau problem in a general Riemannian setting poses several additional challenges with respect to $\R^n$. One important difference is that it not more true that every \emph{closed form} ($d\omega=0$) is also \emph{exact} ($\omega=d\eta$), therefore we should replace the ``having the same boundary'' condition in the Plateau problem statement with ``having the same \emph{homology class}''.

The concept of homology class is quite complex, therefore we will explain here a quite simplified version that applies to submanifolds. Fix an $n$-dimensional Riemannian manifold $M$, we can see every oriented $k$-submanifold $S$ of $M$ also as a linear application from the space of $k$-form of $M$ with \emph{compact support} into $\R$:
\begin{gather*}
\fun{\qua{S}}{\eta\in\symcal{E}^k_c(M)}{\int_S i^*\ton{\eta}\in\R}
\end{gather*}
where $i^*$ is the pullback of the immersion of $S$ in $M$.

Notice now that if $S=M$, $S$ is compact with boundary then we can use the Stokes' theorem to get $\qua{\partial S}(\eta)=\qua{S}(d\eta)$. We use that to define the \emph{boundary} of a linear application $\fun{C}{\symcal{E}^k_c(M)}{\R}$ as follows:
\begin{gather*}
\fun{\partial C}{\eta\in\symcal{E}^{k-1}_c(M)}{C(d\eta)\in\R}
\end{gather*}
and notice that this definition is well-posed.

Additionally, viewing oriented submanifolds as elements of the dual space of $\symcal{E}^k_c(M)$ has the additional advantage to allows us to perform several operations like addition and scalar multiplications. We can now provide our notion of homology class:

\begin{definition}
Let $M$ be an $n$-dimensional Riemannian manifold. Two oriented $k$-submanifolds $R$, $S$ of $M$ are \emph{in the same homology class} if and only if there exists a linear application $\fun{F}{\symcal{E}^{k+1}_c(M)}{\R}$ such that
\begin{gather*}
\qua{R}-\qua{S}=\partial F
\end{gather*}
or equivalently
\begin{gather*}
\int_R i^*_R(\eta)=\int_S i^*(\eta)+F(d\eta)
\end{gather*}
\end{definition}
\begin{xca}
Prove that it is an equivalente relation.
\end{xca}
\begin{remark}
If $F=\qua{T}$ with $T$ oriented $(k+1)$-submanifold by Stokes' theorem we would have $\qua{R}-\qua{S}=\qua{\partial T}$. Additionally, if $S'$ is $S$ with the reversed orientation then $\qua{S'}=-\qua{S}$. Therefore, $R$ and $S$ stay in the same homology class if and only if the ``concatenation'' of $R$ and $S'$ is itself the boundary of some other oriented $k+1$ submanifold.

This is very different fom saying that the concatenation of $R$ and $S'$ is closed (in other words, $\partial\ton{ \qua{R}-\qua{S} }=0$) and depends on the geometric properties of $M$. For example, the two oriented surfaces
\begin{align*}
R=&\ton{\sin\theta\cos t, \cos\theta\cos t, \sin t} \qquad (\theta, t)\in [0, 2\pi]\times[0, \pi]\\
S=&\ton{\sin\theta\cos t, \cos\theta\cos t, -\sin t} \qquad (\theta, t)\in [0, 2\pi]\times[0, \pi]
\end{align*}
are in the same homology class in $\R^3$ but not in $\R^3\setminus\cur{0}$ even if $\partial [R]=\partial [S]$.
\end{remark}

\begin{theorem}
Let $S$ be a calibrated $k$-submanifold with boundary in $M$. Then for any compact subset $K$ of $M$ and every other $k$-submanifold $S'$ of $M$ in the same homology class of $S$ such that $S\setminus K= S'\setminus K$ as manifolds we have $\Hms{k}(S\cap K)\leq\Hms{k}\ton{S'\cap K}$.
\end{theorem}
\begin{proof}[Sketch of the proof.]
Since $S$ is equal to $S'$ outside a compact subset we can just assume that $\omega$ has compact support. Since $\omega$ has comass at most $1$ we have
\begin{gather*}
\int_{S'}i^*_{S'}(\omega)\leq 1\int_{S'}\mathrm{vol}_{S'}=\Hms{k}\ton{S'}
\end{gather*}
and since $S$ is calibrated by $\omega$
\begin{gather*}
\int_Si^*_S(\omega)=\int_S\mathrm{vol}_S=\Hms{k}(S).
\end{gather*}

Let $\fun{F}{\symcal{E}^{k+1}_c}{\R}$ be as in the definition of homology class, then
\begin{gather}\label{calib form}
\Hms{k}(S)=\int_Si^*_S(\omega)=F(d\omega)+\int_{S'}i^*_{S'}(\omega)\leq F(0)+\Hms{k}(S')=\Hms{k}(S')
\end{gather}
since $\omega$ is closed in $M$.
\end{proof}

A relatively vast source of calibrated submanifolds come from complex manifolds:
\begin{theorem}\label{calib even}
Let $S$ a complex $K$-submanifold of $\C^M$. If we see $S$ as a real $2K$-submanifold of $\R^{2M}$ then $S$ is calibrated by $\omega=\omega_0^K/K!$ where
\begin{gather*}
\omega_0\eqdef\sum_{i=1}^{K}dx_{2i-1}\wedge dx_{2i}.
\end{gather*}

In particular, smooth complex manifolds are minimal.
\end{theorem}
The proof of this result follows from the fact that a differentiable function $\fun{f}{\R^{2a}}{\R^{2b}}$ is holomorph when seen as a function from $\C^a$ into $\C^b$ if and only if the Cauchy-Riemann conditions holds
\begin{align*}
\frac{\partial f^{2j}}{\partial x_{2i}} =& \frac{\partial f^{2j-1}}{\partial x_{2i-1}} & \frac{\partial f^{2j}}{\partial x_{2i-1}} =& -\frac{\partial f^{2j-1}}{\partial x_{2i}}
\end{align*}
for every $i=1, \dotsc, a$, $j=1, \dotsc, b$.
\begin{xca}
Prove the theorem when $K=1$.
\end{xca}
\begin{remark}
Clearly theorem \ref{calib even} only applies when the (real) dimension of $S$ is even.
\end{remark}

In the setting of the Reifenberg theorem we do not have $k$-dimensional submanifolds, but a closed subset $S$ with a family of radiuses $r_i=8^{-i}$, points $\cur{p_{i, a}}_a$ and affine subspaces $L_{i, a}=L_{i, p_{i, a}}\in\agrass{\R^n}{k}$, thus we need to find a different way for a calibration to interact with these objects.

First, we need to relax the notion of calibration by introducing $\epsilon$\emph{-calibrations} for $0<\delta<1$. A smooth $k$-form $\omega$ on $\B{2}{0}\subseteq\R^n$ is a $\delta$-calibration if and only if
\begin{itemize}
\item there exists a \emph{constant} form $p\in\Lambda^k\ton{\R^n}$ such that $\abs{\omega(x)-p}\leq\epsilon$ for every $x\in\B{2}{0}$;
\item for every $x\in\R^n$ and every $\xi = \xi_1 \wedge \xi_2 \wedge \dotsb \wedge \xi_k \in \Lambda_k\ton{\R^n}$ we have $\langle\omega(x)|\xi\rangle\leq 1+\epsilon$.
\end{itemize} 

Moreover, for every $x\in\B{2}{0}$ and every $0<r\leq 2$ let $\vec{L}_{x, r}$ be an \emph{oriented} $k$-dimensional affine subspaces of $\R^n$ with $x\in L_{x, r}$ and orientation $\vec{\tau}_{x, r}$, we say $\omega$ \emph{calibrates} $\cur{\vec{L}_{x, r}}_{x, r}$ if and only if 
\begin{gather*}
\langle\omega(x)|\vec{\tau}_{x, r}\rangle\geq 1-\epsilon
\end{gather*}
for every $x, r$.

\begin{theorem}[Rectifiable-Reifenberg with calibrations, \cite{ed_na_va}]
For every $\epsilon>0$ there exists $\delta_0=\delta_0(n, \epsilon)>0$ such that if $S$ is $\delta<\delta_0$ Reifenberg flat on $\B{1}{0}$ with respect to each \emph{oriented} $k$-dimensional affine subspace $\vec{L}_{x, r}$ $\epsilon$-calibrated by some $\omega\in\symcal{E}^k(\B{2}{0})$ then $S\cap\B{1}{0}$ is $k$-rectifiable and
\begin{gather}\label{calib ahlf}
1-C(n)\delta\leq \frac{\Hms{k}\ton{S\cap\B{r}{x}}}{\omega_k r^k}\leq A\ton{n, \epsilon}
\end{gather}
for every $\B{r}{x}\subseteq\B{1}{0}$.

Moreover, $A(n, \epsilon)\to 1$ when $\epsilon\to 0^+$.
\end{theorem}
\begin{remark}
The orientation of $\vec{L}_{x, r}$ is not needed for the Reifenberg flatness, therefore it can be set to make $\langle\omega(y)|\vec{\tau}_{x, r}\rangle$ nonnegative.
\end{remark}
\begin{proof}[Sketch of the proof]
In the classical Reifenberg theorem a discrete sequences of approximations $M_i$ is built by composing functions $\fun{\sigma_{i}}{M_{i-1}}{M_i}$. Instead here a \emph{continuous one-parameter family} of approximants $M_s$ is defined for $0<s\leq\epsilon_0$ with $S_{\epsilon_0}\eqdef L_0\in\agrass{\R^n}{k}$ and
\begin{align*}
\hdist{S\cap\B{1}{0}}{M_s\cap\B{1}{0}}\leq C(n, \epsilon)\delta s&\\
\rhdist{L_{y, s_{\abs{y}}}-y}{\tspace{M_s}{x}}{1}{0}\leq C(n, \epsilon)\delta&\qquad\forall x\in M_s\cap\B{1}{0}, y\in S\cap\B{s}{x}
\end{align*}
with $l>0\rightarrow s_l>0$ piecewise linear and equal to $s$ when $l\leq 1$. In simpler terms, $M_s$ well approximate $S$ and $\tspace{M_s}{x}$ well approximates $L_{x, s}$.

Then, with a suitable orientation $\vec{\gamma}_{x, s}$ of $M_s$ and for $\delta<\delta_0(n, \epsilon)$ we get
\begin{gather*}
\left\langle \omega_0(x)\middle|\vec{\gamma}_{x, s}\right\rangle\geq \left\langle \omega(x)\middle|\vec{\gamma}_{x, s}\right\rangle-c\epsilon\geq \left\langle \omega(y)\middle|\vec{\tau}_{y, s_{\abs y}}\right\rangle-c\epsilon\geq 1-c\epsilon.
\end{gather*}

Since $\omega_0$ is constant we have $d\omega_0=0$, which combined with a suitable control on the ``derivative'' of $M_s$ with respect to $s$ leads to
\begin{gather*}
\int_{M_s\cap\B{1+\varepsilon'}{0}}\omega_0=\int_{M_{\epsilon_0}\cap\B{1+\varepsilon'}{0}}\omega_0=\int_{L_0\cap\B{1+\varepsilon'}{0}}\omega_0\leq 1+C\epsilon
\end{gather*}
(compare it with \eqref{calib form}) which gives us the uniform upper bound $\Hms{k}\ton{M_s\cap\B{1}{0}}\leq \tilde{A}(n, \epsilon)$. In a similar fashion, it is possible to found an uniform lower bound and uniform Ahlfors estimates like in \eqref{calib ahlf} for $M_s$.

Notice that in the proof of the original Reifenberg theorem the (not uniform) estimates on the Lipschitz constants of $\tau_i$ automatically leads to volume bounds on each $M_i=\tau_i\ton{M_0}$, and the main problem for those estimates was that they were not uniform in $i$. Therefore, uniform volume bounds for $M_s$ are very important for the rectifiability of $S$.

Once we got these uniform volume bounds, we can use the Federer-Flemming compactness theorem for integral currents and find $T$ integral current such that $M_{s_i}\to T$ for some $s_i\to 0^+$, in particular $T$ is rectifiable. Then, other kind of estimates allows us to prove that $T$ is exactly $S$ with the orientation induced by $\omega_0$ (since the orientation of each $M_s$ was induced by $\omega_0$) and that \eqref{calib ahlf} holds too.
\end{proof}

\section{Application: singular sets of harmonic maps}
% !TeX root = WestlakeLectureNotes.tex
In this section we sketch some applications of the previous estimates to GMT problems, focussing in particular on the ``easy'' example of harmonic maps. The aim of this section is to give the reader a rough guide to the estimates needed for bounding the quantitative strata and the singular set of minimizing harmonic maps, the details of which can be found for example in \cite{NaVaApprox,nabervaltorta}.

We start by defining what we mean by stationary and minimizing harmonic maps, then we state the main theorem and explain how this improves on the results previously available in literature, and end this section by giving a rough idea for the proof of this result.

\subsection{Harmonic maps}
A harmonic function $u\in C\ton{\overline{\Omega}, \R^k}$ defined on the closure of an open bounded Lipschitz domain $\Omega\subseteq\R^n$ can both be characterized as a $C^2$ function such that $\Delta u=0$ on $\Omega$, a $W^{1, 2}$ function such that $\int_\Omega du(x) \cdot d\varphi(x)\, dx=0$ for every $\varphi\in C^1_c\ton{\Omega, \R^k}$ and as a $W^{1, 2}$ function that is a global minimizer of the Dirichlet energy $\mathrm{Dir}\ton{v, \Omega}\eqdef\frac{1}{2}\int_\Omega\abs{dv(x)}^2\, dx$ among all other functions $v$ such that $\left. v\right|_{\partial \Omega}=\left. u\right|_{\partial \Omega}$.

The equivalence of these definitions is highly sensitive to the nature of the target space, which is Euclidean in this case. The situation in particular changes if we are talking about harmonic maps, which are mappings between two smooth Riemannian manifolds $(\symcal{N}, g), (\symcal{K}, h)$ with $\symcal{K}$ compact without boundary. Since every compact Riemmanian manifold $\symcal{K}$ can be isometrically embedded in some Euclidean space $\R^K$, we can easily define the Sobolev space 
\begin{gather*}
W^{1, 2}\ton{\symcal{N}, \symcal{K}}\eqdef\iset{u\in W^{1, 2}\ton{\symcal{N}, \R^K}}{u(x)\in\symcal{K}\text{ a.e.}}. 
\end{gather*}
With this in hand, we can say that a map $u\in W^{1, 2}\ton{\symcal{N}, \symcal{K}}$ is \emph{harmonic} if and only if it is a \emph{critical point} of the following functional
\begin{gather*}
\mathrm{Dir}\ton{v}\eqdef\frac{1}{2}\int\abs{dv(x)}^2\, d\mathrm{Vol}_{\symcal{N}}(x)\, .
\end{gather*}
In other words, for any sufficiently regular one-parameter family of deformations $\fun{U}{\symcal{N}\times\ton{-\epsilon, \epsilon}}{\symcal{K}}$ such that:
\begin{itemize}
\item $U(x, 0)=u(x)$;
\item there exists a compact subset $N\subseteq\symcal{N}\times\ton{-\epsilon, \epsilon}$ such that $U(x, t)=u(x)$ for $(x, t)\notin N$
\end{itemize}
we have
\begin{gather}\label{variations}
\left.\frac{d}{d t}\right|_{t=0}\int \abs{d_x U(x, t)}^2\, d\mathrm{Vol}_{\symcal{N}}(x)=0.
\end{gather}
There are two very important classes of one-parameter deformations $U$ for $u$:
\begin{description}
\item[Outer variations] $U(x, t)\eqdef\pi_{\symcal{K}}\ton{u(x)+t\varphi(x)}$ where $\abs{t}<\epsilon$, $\varphi\in C^\infty\ton{\symcal{N}, \R^K}$ with $\left.\varphi\right|_{\partial\symcal{N}}\equiv 0$ and $\pi_{\symcal{K}}$ is the closest point projection on $\symcal{K}$ defined in some open neighborhood $O\subseteq\R^K$ of $\symcal{K}$;

\item[Inner variations] $U(x, t)\eqdef u(\phi(x, t))$ with $\fun{\phi}{\symcal{N}\times\ton{-\epsilon, \epsilon}}{\symcal{N}}$ any one-parameter deformation of the identity map in $\symcal{N}$.
\end{description}

A function $u$ satisfies \eqref{variations} for outer variations $U$ if and only if the following Euler-Lagrange equation holds
\begin{gather*}
\int \ton{d u(x)\cdot d\varphi (x)+d^2\pi_{\symcal{K}}(u(x))\qua{\varphi(x), du(x)}\cdot du(x)}\,d\mathrm{Vol}_{\symcal{N}}(x)
\end{gather*}
for every $\varphi\in C^\infty_c\ton{\symcal{N}, \R^K}$. There are other equivalent ways to write this equation using the second fundamental form of the embedding of $\symcal{K}\subset \R^K$, but for the purposes of stratification the inner variation is the most important one, so we will not focus on this. The interested reader can find all the details in \cite{Moser_book}.

\vspace{5mm} More importantly for our estimates, we will consider \emph{stationary harmonic map}, i.e., mappings $u$ that satisfies \eqref{variations} for both inner and outer variations.

A very important property of stationary harmonic maps that does not necessarily hold for weakly harmonic maps is that the normalized Dirichlet energy
\begin{gather*}
\vartheta(u, x, r)\eqdef r^{2-n}\int_{\B{r}{x}}\abs{du(y)}^2\, d\mathrm{Vol}_{\symcal{N}}(y)
\end{gather*}
is \emph{almost monotone} in $r$, that is $r\rightarrow e^{Cr}\vartheta(u, x, r)$ is nondecreasing for some constant $C=C(\symcal{N})$. To be more precise, using stationarity wrt inner variations one can prove that
\begin{gather}\label{eq_monotonicity_formula}
 \frac d{dr} e^{Cr}\vartheta(u, x, r)\geq 2r^{-n}\int_{\partial \B r x} \abs{\ps{\nabla u(y)}{y-x}}^2 d\mathrm{Vol}_{\symcal{N}}(y)\, ,
\end{gather}
and this in turn yields the monotonicity formula.

This result is fundamental for our discussion here, therefore we will only consider stationary harmonic maps. For a more detailed discussion about harmonic maps you can see  for example \cite{jost_harm}.

\begin{figure}
\begin{center}
\includegraphics[scale=1.0]{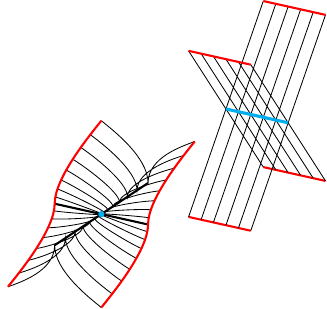}
\end{center}
\caption{Examples of $0$ and $1$-symmetric cones (the equation of the left-side cone is $z\abs{z}=x\abs y$).}\label{sym cones}
\end{figure}

\subsection{Main results}
A stationary harmonic function $\fun{u}{\symcal{N}}{\symcal{K}}$ has much weaker regularity properties compared to Euclidean harmonic maps, in particular they may not be continuous at every point of its domain and its \emph{singular set}
\begin{gather*}
\symcal{S}(u)\eqdef\symcal{N}\setminus\iset{x}{\exists r>0 , \left. u\right|_{\B{r}{x}}\text{ is continuous.}}
\end{gather*}
may be nonempty. For the study of the regularity properties of this singular set, it is interesting to introduce the following \emph{stratification} for $\symcal{S}(s)$:
\begin{gather*}
\symcal{S}^0(u)\subseteq\symcal{S}^1(u)\subseteq\dotsb\subseteq\symcal{S}^{k-1}(u)\subseteq\symcal{S}^k(u)\subseteq\dotsb\subseteq\symcal{S}(u)\subseteq\symcal{N}
\end{gather*}
where ideally each stratum $\symcal{S}^k(u)$ only contains pieces of $\symcal{S}(u)$ with dimensionality at most $k$.

More precisely, we say that a singular point $x\in\symcal{S}(u)$ belongs to a stratum $\symcal{S}^k(u)$ for some $k\in\N_0$ if and only if $u$ is ``far away in the $L^2$ sense'' in any ball centered at $x$ from all $(k+1)$-symmetric maps $\fun{v}{\symcal{N}}{\symcal{K}}$. For simplicity, we will assume for the rest of this chapter that $\symcal{N}=\R^n$. With this assumption, a $(k+1)$-symmetric function $v$ is just a $0$-homogeneous function such that $v(x+y)=v(x)$ for every $x\in \R^n$ and every $y$ belonging to a $(k+1)$-dimensional vector subspace $V\in\grass{\R^n}{k}$.

The rough idea behind this definition of stratification through approximation with $(k+1)$-symmetric maps is that assuming $u$ far away from $(k+1)$-symmetric maps implies that the singular set $\symcal{S}(u)$ at $x$ is far away from all $(k+1)$-symmetric tangent cones at $x$, that is cones which are translation-invariant under translations parallel to some $(k+1)$-dimensional vector subspace of $\R^n$ (see figure \ref{sym cones}). Therefore, the $k$-th stratum $\symcal{S}^k(u)$ should in theory only contain material with dimension at most $k$.

With this definition we are able to classify the points of $\symcal{S}(u)$ with respect to the ``infinitesimal symmetries'' of $u$. Notice that \cite{nabervaltorta} contains also a more quantitative finite-scale version of this stratification, but here we will only focus on the infinitesimal version for ease of exposition.

%  However, in this situation we would instead to be able to check these approximations at a specific scale $r>0$ and with an approximation error below some $\epsilon>0$ instead of just their infinitesimal behaviour. For this reason, in \cite{nabervaltorta} quantitative versions of the standard stratification $\symcal{S}^k$ have been introduced:
% \begin{align*}
% \symcal{S}^k_{\epsilon, r}\eqdef &\iset{x}{\forall r\leq s<1\forall \fun{v_x}{\B{s}{x}}{\symcal{K}}\ (k+1)\text{-symmetric }\fint_{\B{s}{x}}\abs{u(y)-v_x(y)}^2\, dy\geq\epsilon}\\
% \symcal{S}^k_\epsilon \eqdef &\iset{x}{\forall 0< s<1\forall \fun{v_x}{\B{s}{x}}{\symcal{K}}\ (k+1)\text{-symmetric }\fint_{\B{s}{x}}\abs{u(y)-v_x(y)}^2\, dy\geq\epsilon}
% \end{align*}
% where $\fun{v_x}{\B{s}{x}}{\symcal{K}}$ is $(k+1)$-symmetric if and only if, let $\fun{\mathrm{exp}_x}{\tilde{B}\subseteq\tspace{\symcal{N}}{x}}{\B{r}{x}\subseteq\symcal{N}}$ be the exponential map and assuming $\symcal{K}\subseteq\R^K$, the map $v_x\circ\mathrm{exp}_x$ is $0$-homogeneous and translation invariant with respect to all the traslations contained in some $(k+1)$ vector subspace of $\tspace{\symcal{N}}{x}$.

The regularity of the previous stratification has been proved in the following theorem:
\begin{theorem}[Stratification of stationary harmonic maps, \cite{nabervaltorta}]\label{stratificat}
Let $\symcal{N}, \symcal{K}$ be smooth Riemannian manifolds with $\symcal{K}$ compact without boundary. Let $x\in\symcal{N}$ with $\B{2}{x}\subseteq\symcal{N}$ such that
\begin{align*}
\abs{\mathrm{sec}_{\B{2}{x}}}\leq & K_{\symcal{N}} & \mathrm{inj}\ton{\B{2}{x}}\geq & \frac{1}{K_{\symcal{N}}} & \abs{\mathrm{sec}_{\symcal{K}}}\leq & K_{\symcal{K}}\\
\mathrm{inj}\ton{\symcal{K}}\geq &\frac{1}{K_{\symcal{K}}} & \mathrm{diam}\ton{\symcal{K}}\leq & K_{\symcal{K}} & n\eqdef & \dim(\symcal{N})\\
\end{align*}
for some $K_{\symcal{N}}, K_{\symcal{K}}>0$. Let also $\Lambda>0$ such that
\begin{gather*}
\fint_{\B{2}{x}}\abs{du(y)}^2\, d\mathrm{Vol}_{\symcal{N}}(y)\leq\Lambda.
\end{gather*}
Then $\symcal{S}^k(u)$ is $k$-rectifiable for every $k$.

If in addition $u$ is a minimizing harmonic mapping then $\symcal{S}(u)$ is $(n-3)$-rectifiable and there exists $C=C\ton{n, K_{\symcal{N}}, K_{\symcal{K}}, \Lambda}$ such that
\begin{gather*}
\mathrm{Vol}_{\symcal{N}}\ton{\B{r}{\symcal{S}(u)}\cap\B{1}{x}}\leq Cr^3
\end{gather*}
for $r>0$ small, where $\B{r}{U}\eqdef\iset{x\in\symcal{N}}{\dist\ton{x, U}\leq r}$. In particular, $\Hms{n-3}\ton{\symcal{S}(u)\cap\B{1}{x}}\leq C$.
\end{theorem}

\subsection{Main ingredients in the proof} This theorem is a consequence of the following estimates for the quantitative stratifications $\symcal{S}^k_\epsilon(u), \symcal{S}^k_{\epsilon, r}(u)$ of $u$ under the same hypothesis of theorem \ref{stratificat}: for every $\epsilon>0$ there exists $C_\epsilon\eqdef C\ton{n, K_{\symcal{N}}, K_{\symcal{K}}, \Lambda, \epsilon}$ such that
\begin{align*}
\mathrm{Vol}_{\symcal{N}}\ton{\B{r}{\symcal{S}^k_{\epsilon, r}\ton{u}}}\leq& C_\epsilon r^{n-k}\\
\mathrm{Vol}_{\symcal{N}}\ton{\B{r}{\symcal{S}^k_{\epsilon}\ton{u}}}\leq& C_\epsilon r^{n-k}
\end{align*}
for $r>0$ small. To prove these estimates and the rectifiability, we would like to use the Rectifiable-Reifenberg theorem (theorem \ref{t:reifenberg_W1p}) on the quantitative stratifications $\symcal{S}^k_{\epsilon, r}(u), \symcal{S}^k_{\epsilon, r}(u)$ which in turn requires that
\begin{gather}\label{beta est harm}
\int_{S\cap \B{r}{x}}\sum_{i\in\N \text{ s.t. }r_i\leq r}\beta_k^2\ton{\Hms{k}|_S, y, r_i}\,d\Hms{k}\leq \delta^2 r^k
\end{gather}
for $\delta$ sufficiently small, where $\beta_{k}$ are the Jones numbers defined in \eqref{Jones number}. Once we have \eqref{beta est harm}, we are able to use the rectifiable-Reifenberg theorem and prove the previous quantitative estimates.

The stationarity property for $u$ is fundamental here since it allows us to use the monotone quantity $\theta$, and more specifically the full-blown monotonicity formula \eqref{eq_monotonicity_formula}, to bound the $\beta$ numbers of $S$ with $\theta$. In particular, we have that, roughly speaking
\begin{gather}\label{eq_L2best}
 \beta_k^2\ton{\Hms{k}|_{\symcal{S}(u)}, y, r_i}\leq C r^{-k} \int_{\B {r_i}{y}} (\theta(z,2r_i)-\theta(z,r_i/2)) d\Hms{k}|_S(z)\, .
\end{gather}
The details of this estimate can be found for example in \cite[Lemma 7.1]{nabervaltorta} and \cite[theorem 45]{NaVaApprox}. Morally speaking, this is what we need in order to bound the $\beta$ numbers of the singular set in a way that lets us apply Reifenberg's theorem. In practice, there are several technical points that need to be carefully addressed when applying this estimate, like special covering arguments for the singular set and quantitative stratification. We will not go into details here but simply refer the reader to \cite{NaVaApprox} for a polished version of these arguments.

Instead, we will focus on giving a simplified proof of \eqref{eq_L2best} in hopefully convey the most important idea in this argument.

Consider as an easy example a minimizing harmonic map $u:\R^3\to S^2$, and assume that its singular set is $\symcal{S}(u)=\cur{s_1,s_2}\subset \B {1/10}{0}$. By a simple compactness argument, one can show that such a map must satisfy
\begin{gather}
 \min_{\abs e=1} \int_{\B 1 0 \setminus \B {1/2} 0} \abs{\ps{\nabla u(z)}{e}}^2 dz\geq c_0>0\, ,
\end{gather}
where the minimum is taken over all possible directions $e\in \R^3$.

With this in mind, we can exploit the monotoniticy formula \eqref{eq_monotonicity_formula} to show that
\begin{gather*}
 \int_{\B 1 0 \setminus \B {1/2} 0} \abs{\ps{\nabla u(z)}{s_1-s_2}}^2 dz\leq\\
 \leq 2\int_{\B 1 0 \setminus \B {1/2} 0} \abs{\ps{\nabla u(z)}{s_1-z}}^2 dz+2\int_{\B 1 0 \setminus \B {1/2} 0} \abs{\ps{\nabla u(z)}{s_2-z}}^2 dz\leq \\
 \leq C(\theta(s_1,2)-\theta(s_1,1/2))+C(\theta(s_2,2)-\theta(s_2,1/2))\, .
\end{gather*}
Using these two formulas, we obtain
\begin{gather*}
 c_0\leq \abs{s_1-s_2}^{-2} \int_{\B 1 0 \setminus \B {1/2} 0} \abs{\ps{\nabla u(z)}{s_1-s_2}}^2 dz\leq\\
 \leq C(\theta(s_1,2)-\theta(s_1,1/2))+C(\theta(s_2,2)-\theta(s_2,1/2))\, ,
\end{gather*}
which in turn gives
\begin{gather}
 \abs{s_1-s_2}^2\leq \frac{C}{c_0}\ton{\theta(s_1,2)-\theta(s_1,1/2)\theta(s_2,2)-\theta(s_2,1/2)}\, ,
\end{gather}
which is exactly \eqref{eq_L2best} in the simple case $k=0$ and $\symcal{S}(u)=\cur{s_1,s_2}$. The generalization to higher $k$ and more complicated $\symcal{S}(u)$ requires only easy geometrical arguments, see for example \cite{NaVaApprox}.

\subsection{Other applications}
The technique described here can be adapted to other scenarios in GMT, basically every time one can apply Federer's dimension reduction argument, or the standard stratification, one can reasonably hope that the quantiative stratification applies as well. Sometimes the adaptation to different context is almost verbatim, other times it requires a deeper and more detailed analysis. Some example of such adaptations are:
\begin{itemize}
 \item singularities in solutions of obstacle problems \cite{focardi_spadaro}
 \item singularities in free boundary problems \cite{Free-Engelstein}
 \item singularities in $Q$-valued Dirichlet minimizing maps \cite{10}
 \item singularities in liquid crystals \cite{Alper_2}
 \item singularities in domain partition problems \cite{Alper_1}
 \item singularities in noncollapsed limit spaces with Ricci curvature bounded from below \cite{CJN}
 \item singularities for Yang-Mills connections \cite{SID_mills}
 \item singularities for bi-harmonic maps \cite{2-lamm-breiner}
 \item singularities for $p$-harmonic maps \cite{p-vedovato}
 \item singularities in the interface between the disjoint supports of nonnegative subharmonic functions \cite{ACF}
 \item singularities for minimal surfaces \cite{15}
\end{itemize}

Even though the techniques used in many of these adaptations are very similar to the case of harmonic maps, some involve nontrivial extra steps. Here we briefly discuss two such cases, with the aim of pointing out the main differences, without going too much into details.
\subsection{Different degrees of homogeneity}
In the case of harmonic maps, pinching of the monotone quantity $\theta(x,r)-\theta(x,r/2)$ implies that on $\B r x$ the harmonic map $u$ looks close to being $0$-homogeneous, regardless of the value of $\theta(x,r)$. The situation is different in the case of harmonic functions, or $Q$-valued minimizers (studied in \cite{10}), where the monotone quantity is Almgren's frequency $N(x,r)$. In this case, $N(x,r)-N(x,r/2)<\delta$ implies that $u$ is close to being $N(x,r)$ homogeneous, and $N(x,r)$ can of course change as a function of $x$. This implies that more refined estimates are needed to obtain the estimates in this case, and in particular one needs to control quantitatively how the monotone quantity varies in space. This is usually obtained by analyzing the spacial derivative of $N(x,r)$, see for example \cite[proposition 4.3 and section 4.1]{10}.

Similar problems appear in liquid crystals \cite{Alper_2} and optimal partition problems \cite{Alper_1}, and other situations.

\subsection{Ricci limit spaces}
The situation is a lot different in the case of Ricci limit spaces, analyzed in \cite{RiLi}. The authors here consider the structure of limits of sequences of manifolds with Ricci curvature bounded from below. Here the main difference is the lack of an underlying space common to all the elements of the sequence, which makes it quite challenging to define properly the concepts of homogeneity and to state cone-splitting theorems. Indeed, in this case one is forced to work intrinsically, and use harmonic coordinates on the manifolds to apply properly the ideas involved. This presents a lot of challenges, which are more than just technicalities.

%
% Begin bibliography
%
\providecommand{\bysame}{\leavevmode\hbox to3em{\hrulefill}\thinspace}
\providecommand{\MR}{\relax\ifhmode\unskip\space\fi MR }
% \MRhref is called by the amsart/book/proc definition of \MR.
\providecommand{\MRhref}[2]{%
  \href{http://www.ams.org/mathscinet-getitem?mr=#1}{#2}
}
\providecommand{\href}[2]{#2}

\end{document}